\documentclass[11pt]{article}
\usepackage[margin=25mm]{geometry} 
\usepackage[T1]{fontenc}
\usepackage{lmodern}
\usepackage{amsmath,amssymb,amsthm,mathtools}
\usepackage{microtype}
\usepackage[normalem]{ulem} 
\usepackage{tikz}
\usetikzlibrary{arrows.meta}
\usepackage[colorlinks=true,citecolor=blue,linkcolor=blue,urlcolor=blue]{hyperref}

\numberwithin{equation}{section}

\newtheorem{theorem}{Theorem}[section]
\newtheorem{proposition}[theorem]{Proposition}
\newtheorem{lemma}[theorem]{Lemma}
\newtheorem{corollary}[theorem]{Corollary}

\theoremstyle{definition}
\newtheorem{definition}[theorem]{Definition}
\newtheorem{example}[theorem]{Example}
\theoremstyle{remark}
\newtheorem{remark}[theorem]{Remark}
\newtheorem*{remark*}{Remark}

\newcommand{\T}{\mathbb T}
\newcommand{\R}{\mathbb R}
\newcommand{\C}{\mathbb C}
\newcommand{\E}{\mathbb E}
\newcommand{\Pp}{\mathbb P}

\newcommand{\dd}{\,\mathrm d}

\newcommand{\CbE}{\mathrm C\beta\mathrm E}

\newcommand{\ii}{\mathrm{i}}

\DeclareMathOperator*{\re}{Re}

\begin{document}
\title{Smallest gaps of the circular $\boldsymbol\beta$-ensemble for arbitrary $\boldsymbol\beta>0$}
\author{
  Taiyang Xu\thanks{Email: \nolinkurl{taiyang.xu@uclouvain.be} and \nolinkurl{tyxu19@outlook.com}}
\\[0.3em]
  \emph{Research Institute in Mathematics and Physics, UCLouvain}, \\ \emph{1348 Louvain-La-Neuve, Belgium}.
}
\date{\today}
\maketitle
\vspace{-2em}

\begin{abstract}
In the present paper, we study the smallest gaps of the circular $\beta$-ensemble for arbitrary $\beta>0$. 
We show that the point process of rescaled small gaps converges in distribution to a Poisson point process with an explicit intensity, which also gives the limiting distribution of the $k$-th smallest gap for each fixed $k$. 
This work extends the results of Feng and Wei \cite{FengWeiSmall} from positive integer $\beta$ to all $\beta>0$, thereby confirming their conjecture.
Building on Feng--Wei's strategy, our proof uses new analytical inputs to treat arbitrary $\beta>0$, particularly recent results on moments of characteristic polynomials in \cite{AssiotisNajnudel2026,ChhaibiMeliotNajnudelNikeghbali2026}.
\end{abstract}

\begin{quote}
\end{quote}

\setcounter{tocdepth}{2}\tableofcontents

\section{Introduction}\label{sec:smallest-gap}
In the present paper, we consider the circular $\beta$-ensemble (C$\beta$E) of size $n$, which is the probability measure on $[0,2\pi)^n$ with density
\begin{equation}
 p_{n,\beta}(\theta_1,\ldots,\theta_n)
 =\frac1{\mathcal Z_{n,\beta}}
 \prod_{1\leq i<j\leq n}|e^{\mathrm i\theta_i}-e^{\mathrm i\theta_j}|^\beta, \quad \beta>0,
 \label{eq:CbetaE-density}
\end{equation}
where the partition function is given by 
\begin{equation}\label{eq: partition function}
 \mathcal Z_{n,\beta}=\int_{[0,2\pi)^n}\prod_{1\leq i<j\leq n}|e^{\mathrm i\theta_i}-e^{\mathrm i\theta_j}|^\beta\prod_{i=1}^{n}\dd\theta_i.
\end{equation}
By Dyson's integral \cite[Eqs.~(1.10) and~(1.12)]{ForresterWarnaar}, we have
\begin{equation}\label{eq:Selberg Integral}
      \mathcal Z_{n,\beta}=(2\pi)^n\frac{\Gamma(1+n\beta/2)}{\Gamma(1+\beta/2)^n}.
\end{equation}
The density \eqref{eq:CbetaE-density} corresponds to the circular unitary ensemble (CUE) when $\beta=2$, to the circular orthogonal ensemble (COE) when $\beta=1$, and to the circular symplectic ensemble (CSE) when $\beta=4$.
Particle repulsion is characterized by the factor $|e^{\mathrm i\theta_i}-e^{\mathrm i\theta_j}|^\beta$.
Since $n$ gaps are spanning the unit circle, the average length is naturally $2\pi/n$, providing the scale for analyzing typical spacing behaviors.

Eigenvalue spacing statistics have been a central subject in random matrix theory since Wigner's work on nuclear energy levels \cite{Wigner}.
For the classical Gaussian and circular ensembles, local statistics on the mean spacing scale are well understood; see \cite{Mehta} for an overview. 
Bulk universality results extend this description to broad classes of Wigner matrices under suitable assumptions \cite{TV,EYY}.
The attraction of eigenvalue spacing problems is also partially due to the connection with the Riemann zeta function, whose nontrivial zeros are conjectured by Montgomery to share the same local two-point correlations as CUE eigenangles \cite{Montgomery}.

Beyond typical statistical behaviors, the \emph{extreme} spacing of eigenvalues is another topic of interest.
This line of research was initiated by Vinson \cite{Vinson}, who identified the characteristic scale $n^{-4/3}$ for the CUE and determined the limiting distribution of its smallest gap.
Analogous results were also established for the bulk of GUE as well as the unitary invariant ensembles with regular, real-analytic one-cut potentials.
Vinson also provided the heuristics indicating that the largest gap should scale as $\sqrt{\log n}/n$.

Following this, the literature on smallest gaps between eigenvalues of random matrices has been quite rich, particularly in dimension one.
Using a different approach, Soshnikov \cite{Soshnikov} obtained the limiting distribution of smallest gaps for a variety of determinantal point processes with translation-invariant kernels.
Vinson's results were later extended to the $k$-th smallest gaps for the CUE and the bulk of GUE by Ben Arous and Bourgade \cite{BenArousBourgade}, where they established the Poisson point process limit under the $n^{4/3}$ normalization, thereby explicitly characterizing the joint distribution.
These results are further generalized to various one-dimensional point processes; see \cite{FTW} for the GOE, \cite{FLY} for the GSE, \cite{FG} for the several-matrix models, \cite{FengWeiSmall} for the C$\beta$E with $\beta$ being positive integers, \cite{Bourgade,LLM,Zhang} for the generalized Wigner matrices, and \cite{FGY} for zeros of stationary Gaussian processes.
In dimension two, the first result is due to Shi and Jiang \cite{SJ}, where they considered the smallest gaps between planar spectra of the Ginibre ensemble.
This result was extended to general normal matrices by Charlier in \cite{CharlierSmall}, and to non-real bulk eigenvalues of the real Ginibre ensemble by Lopatto and Meeker \cite{LM}, and to small distances between zeros of planar Gaussian analytic functions \cite{FY}.
Related ongoing work by Noda \cite{Noda} studies the transition between one- and two-dimensional smallest gaps.

Regarding the largest gaps, Ben Arous and Bourgade \cite{BenArousBourgade} established the leading order $\sqrt{\log n}/n$ of the largest gaps of CUE and GUE (in the bulk regime), which was firstly predicted by Vinson \cite{Vinson}.
With Gaussian potential, Feng and Wei \cite{FWlarge} subsequently obtained the corresponding limiting fluctuation laws.
Very recently, these results were extended to unitary-invariant random Hermitian matrices beyond Gaussian potential by Charlier \cite{CharlierLarge}.
We also refer to \cite{Moreillon} for the largest bulk gap of the complex Ginibre ensemble.

Returning to the smallest gaps of the circular $\beta$-ensemble, Feng and Wei \cite[Theorem~1.1 and Corollary~1.1]{FengWeiSmall} established a Poisson limit and derived the limiting distributions of the ordered gap lengths for positive integer $\beta$. 
Their result identifies the scale $n^{-(\beta+2)/(\beta+1)}$ and includes COE, CUE and CSE. 
In this paper, we treat every fixed real $\beta>0$. 
Our proof relies on the moments of the characteristic polynomial of C$\beta$E, and on the estimates established in \cite{AssiotisNajnudel2026,ChhaibiMeliotNajnudelNikeghbali2026}.

\subsection{Main results}
Let $0\leq\theta_1<\cdots<\theta_n<2\pi$ be sampled according to \eqref{eq:CbetaE-density}, and set $\theta_{i+n}:=\theta_i+2\pi$ for $1\leq i \leq n$.
Define the point process:
\begin{equation}
 \chi_n=\sum_{j=1}^n
 \delta_{\left(n^{(\beta+2)/(\beta+1)}
             (\theta_{j+1}-\theta_j),\,\theta_j\right)},
 \label{eq:smallest-marked-process}
\end{equation}
where $\delta_{(u,t)}$ is the Dirac measure at $(u,t)$.
For any bounded Borel set $A\subset[0,\infty)$ and any Borel set $I\subset[0,2\pi)$, it is seen that $\chi_n(A\times I)$ counts the gaps whose rescaled lengths $n^{(\beta+2)/(\beta+1)}(\theta_{j+1}-\theta_j)$ lie in $A$ and whose starting angles $\theta_j$ lie in $I$.

The following theorem extends the Poisson count limit in \cite[Theorem~1.1]{FengWeiSmall} to any $\beta>0$.
\begin{theorem}
\label{thm:smallest-marked-Poisson}
For every fixed $\beta>0$, as $n\to+\infty$, the point process $\chi_n$ defined in \eqref{eq:smallest-marked-process} converges in distribution to a Poisson point process $\chi$ with intensity
\begin{equation}
 \E\left[\chi(A\times I)\right]=
 \frac{A_\beta|I|}{2\pi}\int_A u^\beta\,\dd u,
 \label{eq:smallest-marked-rectangle-law}
\end{equation}
for every bounded Borel set $A\subset[0,\infty)$ and every Borel set $I\subset[0,2\pi)$, where
\begin{equation}
 A_\beta=\frac1{2\pi}\left(\frac\beta2\right)^\beta
 \frac{\Gamma(1+\beta/2)^3}
      {\Gamma(1+\beta)\Gamma(1+3\beta/2)},
 \label{eq:smallest-gap-A-beta}
\end{equation}
and $|I|$ denotes Lebesgue measure.
\end{theorem}
\begin{remark}\label{remark: A_beta}
The constant $A_\beta$, which appears as $A_\beta/(\beta+1)$ in Forrester's heuristic discussion of the smallest gap \cite[Exercise~14.6.5, p.~697]{ForresterLogGases}, is derived for $\beta\geq1$ in \cite[Lemma~1.1]{FengWeiSmall} by using the Selberg integral and the asymptotics of Gamma-function.  
\end{remark}

For $1\leq k\leq n$, denote by $s_k^{(n)}$ the $k$-th smallest gap among $\theta_{j+1}-\theta_j$, $1\leq j\leq n$, including the gap across the origin.
Then we have the limiting distribution of the $k$-th smallest gap for arbitrary $\beta>0$.
\begin{corollary}
\label{thm:smallest-gap}
Fix $\beta>0$ and a positive integer $k$.  Defining the normalized gap
\begin{equation}
 \tau_k^{(n)}
 :=n^{(\beta+2)/(\beta+1)}
   \left(\frac{A_\beta}{\beta+1}\right)^{1/(\beta+1)}s_k^{(n)},
 \label{eq:normalized-kth-smallest}
\end{equation}
we have 
\begin{equation}
 \lim_{n\to\infty}\Pp(\tau_k^{(n)}\in A)
 =\int_A\frac{\beta+1}{(k-1)!}
       x^{k(\beta+1)-1}e^{-x^{\beta+1}}\,\dd x,
 \label{eq:normalized-kth-smallest-law}
\end{equation}
for every bounded interval $A\subset[0,\infty)$.
\end{corollary}

In particular, Theorem~\ref{thm:smallest-marked-Poisson} and Corollary~\ref{thm:smallest-gap} hold for COE, CUE and CSE with
\begin{equation*}
      A_1=\frac{1}{24}, \qquad A_2=\frac{1}{24\pi} \qquad A_4=\frac{1}{270\pi}.
\end{equation*}

\subsection{Correlation functions and characteristic polynomials}
First, we review some basic concepts that are used throughout the text.
\paragraph{Correlation functions and factorial moments.}
Let
$$
      \xi=\sum_i\delta_{X_i}
$$
be a simple, locally finite point process on $\mathbb R$.
For any integer $m\geq1$, define the point process on $\mathbb R^m$ by
$$
      \xi^{(m)}
      =\sum_{\substack{i_1,\ldots,i_m\\
             i_r\ne i_s\ (1\leq r<s\leq m)}}
        \delta_{(X_{i_1},\ldots,X_{i_m})}.
$$
Assume that $\xi$ admits a locally integrable $m$-point correlation function $\rho^{(m)}$ with respect to Lebesgue measure, so that, for any bounded Borel sets $B_1,\ldots,B_m\subset\mathbb R$,
\begin{equation}\label{eq:rectangle identity}
      \E\bigl[\xi^{(m)}(B_1\times\cdots\times B_m)\bigr]
      =\int_{B_1\times\cdots\times B_m}\rho^{(m)}(x_1,\ldots,x_m)\dd x_1\cdots\dd x_m.
\end{equation}
For any bounded Borel set $B\subset\mathbb R$, the count
$\xi^{(m)}(B^m)$ is the number of ordered selections of $m$ distinct
points among the $\xi(B)$ points in $B$.  Hence
$$
      \xi^{(m)}(B^m)=\frac{\xi(B)!}{(\xi(B)-m)!},
$$
where the factorial ratio is interpreted as zero when $\xi(B)<m$.
Taking $B_1=\cdots=B_m=B$, one has
\begin{equation}
      \E\!\left[\frac{\xi(B)!}{(\xi(B)-m)!}\right]
      =\E\bigl[\xi^{(m)}(B^m)\bigr]
      =\int_{B^m}\rho^{(m)}(x_1,\ldots,x_m)\dd x_1\cdots\dd x_m,
\end{equation}
which is called the $m$-th factorial moment of the random variable $\xi(B)$.

In $\CbE_n$, we denote by $\rho_{n,\beta}^{(m)}$ the $m$-point correlation function of the point process
$\sum_{j=1}^n\delta_{\theta_j}$ with respect to angular Lebesgue measure.
Equivalently, for every positive integer $m$ and every nonnegative measurable function $f$ on $[0,2\pi)^m$, one has
\begin{equation}
 \E_{\CbE_n}\sum_{\substack{1\leq i_1,\ldots,i_m\leq n\\
                   i_1,\ldots,i_m\ {\rm distinct}}}
 f(\theta_{i_1},\ldots,\theta_{i_m})
 =\int_{[0,2\pi)^m}f(\mathbf t)
   \rho_{n,\beta}^{(m)}(\mathbf t)\prod_{j=1}^m\dd t_j,
 \label{eq:smallest-correlation-definition}
\end{equation}
where $\mathbf t=(t_1,\ldots,t_m)$.

Indeed, taking $f(\mathbf t)=\prod_{j=1}^m1_{B_j}(t_j)$, with $B_1,\ldots,B_m$ being Borel subsets of $[0,2\pi)$, one can recover the form as in \eqref{eq:rectangle identity}.
For $1\leq m\leq n$, it follows from \eqref{eq:CbetaE-density} and \eqref{eq:smallest-correlation-definition} that
$$
\rho_{n,\beta}^{(m)}(\mathbf t)
      =\frac{n!}{(n-m)!}\int_{[0,2\pi)^{n-m}}p_{n,\beta}(\mathbf t,\mathbf u)\prod_{r=1}^{n-m}\mathrm du_r,
$$
which could be further distinguished into three types of interactions:
\begin{multline}
 \rho_{n,\beta}^{(m)}(\mathbf t)
 =\frac{n!}{(n-m)!\,\mathcal Z_{n,\beta}}
 \prod_{1\leq i<j\leq m}|e^{\mathrm it_i}-e^{\mathrm it_j}|^\beta\\
 \times\int_{[0,2\pi)^{n-m}}
 \prod_{1\leq r<s\leq n-m}|e^{\mathrm iu_r}-e^{\mathrm iu_s}|^\beta
 \prod_{i=1}^m\prod_{r=1}^{n-m}
 |e^{\mathrm it_i}-e^{\mathrm iu_r}|^\beta\prod_{r=1}^{n-m}\dd u_r.
 \label{eq:correlation-density-integral}
\end{multline}
An empty product or integral is understood as $1$, and we set $\rho_{n,\beta}^{(m)}=0$ for $m>n$.

\paragraph{The characteristic polynomial.}
For a positive integer $N$, let $u_1,\ldots,u_N$ be sampled from $\CbE_N$.  
We define the characteristic polynomial by
\begin{equation}\label{eq: characteristic polynomial}
      P_N(z):=\prod_{r=1}^N(z-e^{\mathrm iu_r}), \qquad P_0(z):=1.
\end{equation}
Setting $N=n-m\geq 1$ in \eqref{eq:correlation-density-integral} and \eqref{eq: characteristic polynomial}, we can rewrite the integral in \eqref{eq:correlation-density-integral} as
$$
 \int_{[0,2\pi)^N}
 \prod_{1\leq r<s\leq N}|e^{\ii u_r}-e^{\ii u_s}|^\beta
 \prod_{i=1}^m\prod_{r=1}^N
 |e^{\ii t_i}-e^{\ii u_r}|^\beta\prod_{r=1}^N\dd u_r
 =\mathcal Z_{N,\beta}\,
 \E_{\CbE_N}\prod_{i=1}^m|P_N(e^{\ii t_i})|^\beta,
$$
where the partition function  $\mathcal Z_{N,\beta}$ corresponding to $\CbE_N$ is defined via \eqref{eq: partition function}.
Hence, we have
\begin{equation}\label{eq:corrlation function in terms of moments of CP}
 \rho_{n,\beta}^{(m)}(\mathbf t)
 =\frac{n!}{(n-m)!}\frac{\mathcal Z_{N,\beta}}{\mathcal Z_{n,\beta}}
 \prod_{1\leq i<j\leq m}|e^{\ii t_i}-e^{\ii t_j}|^\beta\,
 \E_{\CbE_N}\prod_{i=1}^m|P_N(e^{\ii t_i})|^\beta.
\end{equation}
The estimates for the moments of $P_N$ will be crucial in our analysis.

\subsection{Strategy of the proof and main lemmas}\label{sec:strategy}
The strategy to prove Theorem~\ref{thm:smallest-marked-Poisson} follows \cite[Section~1.3]{FengWeiSmall}, with new analytical ingredients required to treat arbitrary $\beta>0$.
First, we reduce the desired convergence to that of the factorial moments of $\chi_n$.
Unlike the CUE \cite{BenArousBourgade}, the general $\CbE$ lacks determinantal structures to correlation functions.
To address this, Feng and Wei \cite{FengWeiSmall} made very delicate estimates of the integrals of the correlation functions for positive integers $\beta$.
To extend this to general $\beta>0$, we rewrite such integrals via the moments of the characteristic polynomial, completing the analysis by using some estimates obtained in \cite{AssiotisNajnudel2026,ChhaibiMeliotNajnudelNikeghbali2026}.

Indeed, by \cite[Proposition~2.1]{BenArousBourgade}, a sufficient condition for Theorem~\ref{thm:smallest-marked-Poisson} is the following convergence:
\begin{equation}\label{eq:adjacent-factorial-moment-target}
      \lim_{n\to\infty}\E\left(\frac{\left(\chi_n\left(A\times I\right)\right)!}{\left(\chi_n\left(A\times I\right)-k\right)!}\right)
      =\left(\int_A u^\beta\,\dd u\right)^k
  \left(\frac{A_\beta|I|}{2\pi}\right)^k,
\end{equation}
for each fixed positive integer $k$, every bounded Borel set $A\subset[0,\infty)$, and every Borel set $I\subset[0,2\pi)$.
The restriction to consecutive angles in \eqref{eq:smallest-marked-process} makes this convergence hard to evaluate directly.
We therefore introduce the following auxiliary point process, as in \cite{FengWeiSmall}, which counts all ordered pairs of distinct particles.
Define
$$
 (\theta_j-\theta_i\bmod2\pi)
 =\begin{cases}
   \theta_j-\theta_i,&\theta_j>\theta_i,\\
   \theta_j-\theta_i+2\pi,&\theta_j<\theta_i,
  \end{cases}
$$
and
\begin{equation}
\widetilde\chi_n=\sum_{\substack{1\leq i,j\leq n\\i\ne j}}\delta_{Z_n(i,j)} \quad \text{with} \quad
 Z_n(i,j)=\left(n^{(\beta+2)/(\beta+1)}
             (\theta_j-\theta_i\bmod2\pi),\,\theta_i\right).
 \label{eq:auxiliary-all-pair-process}
\end{equation}
It is seen that 
\begin{equation}
     \chi_n \leqslant \widetilde{\chi}_n. 
\end{equation}

In Section~\ref{sec:prove first key lemma}, we will prove the following lemma.
\begin{lemma}
\label{lem:adjacent-pair-comparison}
For every $\beta>0$, every bounded Borel set $A\subset[0,\infty)$, and every Borel set $I\subset[0,2\pi)$,
\begin{equation}
 \chi_n(A\times I)-\widetilde\chi_n(A\times I)
 \longrightarrow 0,
 \label{eq:adjacent-pair-comparison}
\end{equation}
in probability.
\end{lemma}
The proof of this lemma relies on the estimates of the integral of the $3$-point correlation functions.
In \cite{BenArousBourgade}, all the estimates can be derived via the determinantal structure of the correlation kernel for $\beta=2$. 
For general $\beta$, the correlation functions can only be expressed in terms of the integrals of the joint density function.
Differing from the analysis in \cite{FengWeiSmall}, we express these integrals in terms of the moments of the characteristic polynomial, and apply a uniform bound in \cite{AssiotisNajnudel2026}; see Proposition~\ref{prop:external-moment-bound} and the proof of Lemma~\ref{lem:uniform-repulsion} below.

In view of Lemma~\ref{lem:adjacent-pair-comparison}, it is sufficient to establish the following factorial moment limit for the auxiliary point process
\begin{equation}\label{eq:auxiliary-factorial-moment-limit}
      \lim_{n\to\infty}\E\left(\frac{\left(\widetilde\chi_n\left(A\times I\right)\right)!}{\left(\widetilde\chi_n\left(A\times I\right)-k\right)!}\right)
      =\left(\int_A u^\beta\,\dd u\right)^k
  \left(\frac{A_\beta|I|}{2\pi}\right)^k,
\end{equation}
for each fixed positive integer $k$, every bounded Borel set $A\subset[0,\infty)$, and every Borel set $I\subset[0,2\pi)$.
This limit was proved by using \cite[Lemmas 1.3 and 1.4]{FengWeiSmall}; in particular, the proof of Lemma~1.4 there requires integer $\beta>0$. 
For general $\beta>0$, two analogous lemmas (Lemmas~\ref{lem:factorial-moment-reduction} and \ref{lem:collision-coefficient-limit}) are established below, and \eqref{eq:auxiliary-factorial-moment-limit} is the direct consequence of them.

\begin{lemma}\label{lem:factorial-moment-reduction}
For any bounded Borel set $A\subset[0,\infty)$, any Borel set $I\subset[0,2\pi)$, and any $\beta>0$ and any positive integer $k\ge 1$, we have, as $n\to\infty$,
\begin{equation}
 \E\!\left[\frac{\widetilde\chi_n(A\times I)!}
 {(\widetilde\chi_n(A\times I)-k)!}\right]
 =\left(\int_Au^\beta\,\dd u\right)^kB_{n,k}(I)+o(1).
 \label{eq:auxiliary-factorial-moment-reduction}
\end{equation}
Here, for $n\geq2k$,
\begin{equation}
 B_{n,k}(I):=\int_{I^k}G_{n,k}(\mathbf t)\prod_{j=1}^k\dd t_j,
 \label{eq:localized-collision-coefficient}
\end{equation}
and
\begin{align}
 G_{n,k}(\mathbf t)
 :=\frac{n!\,\mathcal Z_{N,\beta}}
 {N!\,\mathcal Z_{n,\beta}\,n^{k(\beta+2)}}
 \prod_{1\leq i<j\leq k}
 |e^{\mathrm it_i}-e^{\mathrm it_j}|^{4\beta}
 \E_{\CbE_N}\prod_{j=1}^k|P_N(e^{\mathrm it_j})|^{2\beta},
 \label{eq:fh-collision-density}
\end{align}
with $N=n-2k$, $\mathbf t=(t_1,\ldots,t_k)$, and $P_N$ defined in \eqref{eq: characteristic polynomial}.
For $n<2k$, we set $G_{n,k}=0$ and $B_{n,k}(I)=0$.
\end{lemma}

To prove Lemma~\ref{lem:factorial-moment-reduction}, we introduce the following auxiliary process
\begin{equation}
 \Xi_{n,k}
 =\sum_{\substack{1\leq i_1,j_1,\ldots,i_k,j_k\leq n\\
                   \text{all }2k\text{ indices distinct}}}
   \delta_{(Z_n(i_1,j_1),\ldots,Z_n(i_k,j_k))},
 \label{eq:auxiliary-distinct-endpoint-process}
\end{equation}
where $Z_n(i,j)$ is defined in \eqref{eq:auxiliary-all-pair-process}.
It could be seen that $\Xi$ denotes the counting measure on $E^k:=([0,\infty)\times\T)^{k}$ with $\T=\mathbb{R}/(2\pi\mathbb{Z})$ for which all $2k$ particles are distinct\footnote{For example, when $k=2$, the pairs $(1,2)$ and $(2,3)$ are different but share particle $2$, so this selection is excluded from $\Xi_{n,2}$.
The pairs $(1,2)$ and $(3,4)$ involve four different particles, so this selection is included in $\Xi_{n,2}$.}.
This $\Xi_{n,k}$ corresponds to $\rho^{(k,n)}$ in
\cite[Section~1.3]{FengWeiSmall}.
Following the same decomposition, it suffices to establish the following
two convergences for $B=A\times I$:
\begin{equation}
 \E\!\left[\frac{\widetilde\chi_n(B)!}
 {(\widetilde\chi_n(B)-k)!}\right]
 -\E\Xi_{n,k}(B^k)\longrightarrow0,
 \qquad n\to\infty,
 \label{eq:auxiliary-shared-particle-reduction}
\end{equation}
and
\begin{equation}
 \E\Xi_{n,k}(B^k)
 -\left(\int_Au^\beta\,\dd u\right)^k B_{n,k}(I)
 \longrightarrow0,
 \qquad n\to\infty.
 \label{eq:auxiliary-collision-reduction}
\end{equation}
In Section~\ref{sec:shared-particle-contributions}, one will see that the first convergence excludes the configurations where two different short pairs share a particle.
The second convergence approximates the contribution of $k$ pairs involving $2k$ distinct particles by the integral in \eqref{eq:localized-collision-coefficient}.

It remains to determine the limit of $B_{n,k}(I)$. 
\begin{lemma}
\label{lem:collision-coefficient-limit}
For every fixed $\beta>0$, every positive integer $k$, and every Borel
set $I\subset[0,2\pi)$,
\begin{equation}
 B_{n,k}(I)\longrightarrow
 \left(\frac{A_\beta|I|}{2\pi}\right)^k,
 \qquad n\to\infty.
 \label{eq:localized-collision-coefficient-limit}
\end{equation}
\end{lemma}
This limit could be determined with the assistance of a Fisher--Hartwig type asymptotic formula established in \cite[Theorem~A]{ChhaibiMeliotNajnudelNikeghbali2026}; see Proposition~\ref{prop:fh-moment-formula} below.

\subsection{Comparison with Feng-Wei's work}
The current work has the same strategy as stated in \cite[Section~1.3]{FengWeiSmall}, but the implementation differs substantially.
For $n\geq2k$, put $N=n-2k$.
By the definition of $P_N$ and the density
\eqref{eq:CbetaE-density}, we have
\begin{multline}
 G_{n,k}(\mathbf t)
 =\frac{n!}{N!\,\mathcal Z_{n,\beta}\,n^{k(\beta+2)}}
 \prod_{1\leq i<j\leq k}
 |e^{\mathrm it_i}-e^{\mathrm it_j}|^{4\beta}\\
 \times\int_{[0,2\pi)^N}
 \prod_{1\leq r<s\leq N}
 |e^{\mathrm iu_r}-e^{\mathrm iu_s}|^\beta
 \prod_{j=1}^k\prod_{r=1}^N
 |e^{\mathrm it_j}-e^{\mathrm iu_r}|^{2\beta}
 \prod_{r=1}^N\dd u_r.
\end{multline}
For $N=0$, the integral and expectation are understood as $1$, with $\mathcal Z_{0,\beta}=1$.
Integrating over $I^k$ as in \eqref{eq:localized-collision-coefficient}, it follows
\begin{equation}
 B_{n,k}(I)
 =\frac{n!}{(n-2k)!\,n^{(2+\beta)k}}
   \frac{\mathcal Z_{n-2k,k,\beta}(I)}{\mathcal Z_{n,\beta}},
 \label{eq:localized-coefficient-partition-function}
\end{equation}
where, for nonnegative integers $n_1,n_2$ and a Borel set
$I\subset[0,2\pi)$,
\begin{align*}
 \mathcal Z_{n_1,n_2,\beta}
 &:=\int_{[0,2\pi)^{n_1+n_2}}
 \prod_{1\leq r<s\leq n_1+n_2}
 |e^{\mathrm iz_r}-e^{\mathrm iz_s}|^{\beta q_rq_s}
 \prod_{r=1}^{n_1+n_2}\dd z_r, \\
 \mathcal Z_{n_1,n_2,\beta}(I)
 &:=\int_{[0,2\pi)^{n_1}\times I^{n_2}}
 \prod_{1\leq r<s\leq n_1+n_2}
 |e^{\mathrm iz_r}-e^{\mathrm iz_s}|^{\beta q_rq_s}
 \prod_{r=1}^{n_1+n_2}\dd z_r,
\end{align*}
with
\[
 q_r=\begin{cases}
 1,&1\leq r\leq n_1,\\
 2,&n_1<r\leq n_1+n_2.
 \end{cases}
\]
These are the partition functions of a circular logarithmic gas with
$n_1$ particles of charge $1$ and $n_2$ particles of charge $2$,
as in \cite[Eqs.~(2)--(3)]{FengWeiSmall}.
In $\mathcal Z_{n_1,n_2,\beta}(I)$, only the charge-$2$ particles
are restricted to $I$.

For fixed $k$, we have $n!/((n-2k)!n^{2k})\to1$. 
Thus \eqref{eq:localized-collision-coefficient-limit} is equivalent to the limit of the corresponding partition function.
For positive integer $\beta$, Feng and Wei established this limit in \cite[Lemma~1.4]{FengWeiSmall}.
Their proof in \cite[Section~8]{FengWeiSmall} uses induction on $k$,
the reduction in \cite[Lemma~1.3]{FengWeiSmall}, and the following upper bound \cite[Eq.~(19)]{FengWeiSmall}
$$
 \limsup_{n\to\infty}
 \frac{\mathcal Z_{n-4,2,\beta}(I)}
      {\mathcal Z_{n,\beta}n^{2\beta}}
 \leq\left(\frac{A_\beta|I|}{2\pi}\right)^2.
$$
They prove this upper bound using Selberg-integral estimates and properties of generalized hypergeometric functions \cite[Section~7]{FengWeiSmall}.
The integer restriction on $\beta$ arises from their use of these hypergeometric functions.

Instead, a representation in terms of moments of the characteristic polynomial \eqref{eq:fh-collision-density} is introduced here.
The Fisher--Hartwig type asymptotics {\cite[Theorem~A, Eq.~(1.6)]{ChhaibiMeliotNajnudelNikeghbali2026}} helps to construct Lemma~\ref{lem:fh-moment-asymptotic} below, which further gives the limit of $G_{n,k}(\mathbf t)$.
The uniform bound for $G_{n,k}(\mathbf t)$ (see \eqref{eq:fh-collision-density-bound}) then allows us to apply dominated convergence on $I^k$ and prove Lemma~\ref{lem:collision-coefficient-limit} for every fixed $\beta>0$.

In addition, we also adapt two estimates to arbitrary $\beta>0$.
We derive the uniform correlation bound in Lemma~\ref{lem:uniform-repulsion} from the joint moment estimate of Assiotis and Najnudel \cite{AssiotisNajnudel2026}.
For the translation estimate in Lemma~\ref{lem:smallest-polynomial-translation}, we use the $L^p$ Bernstein inequality for $p>0$ \cite[Theorem~1.3]{ErdelyiBernstein}, replacing the finite Fourier expansion for integer $\beta$ in \cite[Lemma~4.1]{FengWeiSmall}.

\subsection{Proofs of Theorem~\ref{thm:smallest-marked-Poisson} and Corollary~\ref{thm:smallest-gap}}
Assuming Lemmas~\ref{lem:adjacent-pair-comparison}, \ref{lem:factorial-moment-reduction}, and~\ref{lem:collision-coefficient-limit} from Subsection~\ref{sec:strategy}, we now prove Theorem~\ref{thm:smallest-marked-Poisson} and Corollary~\ref{thm:smallest-gap}.

\begin{proof}[Proof of Theorem~\ref{thm:smallest-marked-Poisson}]
For every fixed integer $j\geq1$,
Lemmas~\ref{lem:factorial-moment-reduction} and~\ref{lem:collision-coefficient-limit} give \eqref{eq:auxiliary-factorial-moment-limit}.
Therefore, by Lemma~\ref{lem:adjacent-pair-comparison}, it also holds true for $\chi_n(A\times I)$.

This completes the proof of Theorem~\ref{thm:smallest-marked-Poisson}.
\end{proof}

\begin{proof}[Proof of Corollary~\ref{thm:smallest-gap}]
Taking $A=(0,x]$ and $I=[0,2\pi)$ in Theorem~\ref{thm:smallest-marked-Poisson}, we have
\begin{equation}
 \chi_n((0,x]\times[0,2\pi))\overset{\mathrm d}{\longrightarrow}
 \operatorname{Poisson}\!\left(\frac{A_\beta}{\beta+1}x^{\beta+1}\right).
 \label{eq:smallest-count-Poisson}
\end{equation}
For $x\geq0$, the definition of $s_k^{(n)}$ leads to the equivalent event
\begin{equation}
 \{n^{(\beta+2)/(\beta+1)}s_k^{(n)}>x\}
 =\{\chi_n((0,x]\times[0,2\pi))\leq k-1\},\qquad 1\leq k\leq n.
 \label{eq:kth-smallest-count-event}
\end{equation}
Together with \eqref{eq:smallest-count-Poisson}, we therefore get
\begin{equation}
 \lim_{n\to\infty}
 \Pp\!\left(n^{(\beta+2)/(\beta+1)}s_k^{(n)}>x\right)
 =e^{-A_\beta x^{\beta+1}/(\beta+1)}
  \sum_{r=0}^{k-1}
  \frac{[A_\beta x^{\beta+1}/(\beta+1)]^r}{r!},\quad x\geq0.
 \label{eq:kth-smallest-gap-limit}
\end{equation}
By \eqref{eq:normalized-kth-smallest},
\[
 \Pp(\tau_k^{(n)}>x)
 =\Pp\!\left(n^{(\beta+2)/(\beta+1)}s_k^{(n)}
       >x\left(\frac{\beta+1}{A_\beta}\right)^{1/(\beta+1)}\right).
\]
Substituting this threshold into \eqref{eq:kth-smallest-gap-limit}
replaces $A_\beta x^{\beta+1}/(\beta+1)$ by $x^{\beta+1}$, and hence
\begin{equation}
 \lim_{n\to\infty}\Pp(\tau_k^{(n)}>x)
 =e^{-x^{\beta+1}}\sum_{r=0}^{k-1}
       \frac{x^{r(\beta+1)}}{r!},\qquad x\geq0.
 \label{eq:normalized-kth-smallest-survival}
\end{equation}
The right-hand side is a continuous survival function, and the limiting density is given by
\[
 -\frac{\dd}{\dd x}\left(
 e^{-x^{\beta+1}}\sum_{r=0}^{k-1}\frac{x^{r(\beta+1)}}{r!}
 \right)
 =\frac{\beta+1}{(k-1)!}x^{k(\beta+1)-1}e^{-x^{\beta+1}},
 \qquad x>0.
\]
This proves \eqref{eq:normalized-kth-smallest-law} for every bounded interval.
\end{proof}

\paragraph{Organization of the rest of the paper.}
As a preliminary part, the estimates for moments of characteristic polynomials, correlation functions and polynomial integrals are collected in Section~\ref{sec:auxiliary-estimates}.
We prove Lemmas~\ref{lem:adjacent-pair-comparison}, \ref{lem:factorial-moment-reduction} and~\ref{lem:collision-coefficient-limit} in Sections~\ref{sec:prove first key lemma}--\ref{sec:coefficients}, respectively.

\paragraph{Notations.} Throughout this paper, the following notations will be used.
\begin{itemize}
\item For $\CbE_n$, let $\E$ and $\Pp$ denote expectation and probability, respectively. 
The subscript is omitted unless the ensemble size differs from $n$ or requires emphasis (e.g., $\E_{\CbE_n}$ and $\E_{\CbE_N}$). 

\item The positive constants like $C_{\beta ,k}$ depend only on their subscripts, and might vary from line to line. 
Subscripts on \(O(\cdot)\) denote implicit constant dependence.

\item We usually write $1_B$ for the indicator function of a Borel set $B$.
We denote by $|I|$ the Lebesgue measure if $I$ is a Borel set, and by $|J|$ or $\#J$ the cardinality if $J$ is a finite set.

\item All angular integrals are taken with respect to Lebesgue measure.
Functions of angular variables, including the correlation densities, are extended $2\pi$-periodically in each variable when necessary.
\end{itemize}

\paragraph{Acknowledgments.} 
The author thanks Christophe Charlier for bringing this problem to his attention, and for his comments on the manuscript.
The author would also like to thank Dong Yao for sharing many insights into \emph{extreme spacing} during the author's stay in China.
Many thanks extend to Renjie Feng for pointing out the original source of the constant $A_\beta$ (see Remark~\ref{remark: A_beta}).

The author's work was supported by the European Research Council (ERC), Grant Agreement No. 101115687.

\paragraph{AI use disclosure and discussions.}
During the preparation of the paper, generative AI tools (ChatGPT 5.6 Sol Ultra and 6 Astra) were used extensively.
Mathematically, these tools pointed out:
\begin{itemize}
      \item the uniform bound established in \cite{AssiotisNajnudel2026}, which motivates us to rewrite the integral of the correlation function via the moments of the characteristic polynomial, and shapes the overall technical path of the paper.
      \item the Bernstein-type inequality in \cite{ErdelyiBernstein}, which helps to establish Lemma~\ref{lem:smallest-polynomial-translation}, thereby overcoming the technical difficulty in the proof of Lemma~\ref{lem:smallest-weighted-fusion}.
\end{itemize}
In addition, AI tools were also used in proofreading and general editing. The author takes full responsibility for the content of the paper.

\section{Preliminary estimates}\label{sec:auxiliary-estimates}
This section collects several estimates of quantities for the circular $\beta$-ensemble, which will be utilized to prove our main lemmas.

\subsection{Moments of characteristic polynomials}

We need the following joint moment bound for $P_N$ defined in \eqref{eq: characteristic polynomial}.
\begin{proposition}[\cite{AssiotisNajnudel2026}]
\label{prop:external-moment-bound}
For fixed $\beta>0$, a positive integer $m$, and positive real numbers $\mathbf{q}=(q_1,\ldots,q_m)$, we have
\begin{equation}
 \E_{\CbE_N}\prod_{i=1}^m|P_N(e^{\mathrm it_i})|^{q_i}
 \leq C_{\beta,m,\mathbf q}N^{\sum_{i=1}^m q_i^2/(2\beta)}
 \prod_{1\leq i<j \leq m}\min\{N,|e^{\mathrm it_i}-e^{\mathrm it_j}|^{-1}\}^{q_iq_j/\beta},
 \label{eq:external-moment-bound}
\end{equation}
where the constant $C_{\beta,m,\mathbf q}$ depends only on $\beta$, $m$ and $\mathbf q$.
\end{proposition}

The moment bound \eqref{eq:external-moment-bound} is stated in \cite[Section~1.4]{AssiotisNajnudel2026}, and obtained there from \cite[Proposition~3.5]{AssiotisNajnudel2026}.
There are three more points required to be clarified. 
First, the characteristic polynomial in \cite{AssiotisNajnudel2026} is $\mathsf X_N(z)=\prod_{r=1}^N(1-ze^{-\mathrm iu_r})$, which satisfies $|\mathsf X_N(z)|=|P_N(z)|$.
Second, the factor $\min\{N,(2|\sin((t_i-t_j)/2)|)^{-1}\}$ in their bound is also identical to the minimum in \eqref{eq:external-moment-bound} due to $|e^{\mathrm it_i}-e^{\mathrm it_j}|=2\left|\sin((t_i-t_j)/2)\right|$.
Finally, the substitution $q_i=2s_i$ in their formula gives the exponents displayed in \eqref{eq:external-moment-bound}.

In a recent paper \cite{ChhaibiMeliotNajnudelNikeghbali2026}, Fisher--Hartwig type asymptotics for joint moments of characteristic polynomials are established.
\begin{proposition}[{\cite[Theorem~A, Eq.~(1.6)]{ChhaibiMeliotNajnudelNikeghbali2026}}]
\label{prop:fh-moment-formula}
Let $\beta>0$, and let $K\subset(-1,\infty)^m$ be compact, where $m>0$ is an integer.
There exists $\eta>0$, depending only on $\beta$, $m$, and $K$, such that, for every fixed $\delta>0$, as $N\to\infty$,
\begin{multline}
 \E_{\CbE_N}\prod_{j=1}^m|P_N(e^{\mathrm it_j})|^{q_j}
 =N^{\frac1{2\beta}\sum_{j=1}^m q_j^2}
 \left(\prod_{j=1}^m C_\beta(q_j)\right)
 \prod_{1\leq i<j\leq m}
 |e^{\mathrm it_i}-e^{\mathrm it_j}|^{-q_iq_j/\beta}
 \bigl(1+O(N^{-\eta})\bigr),
 \label{eq:fh-general-moment-asymptotic}
\end{multline}
uniformly for $\mathbf q=(q_1,\ldots,q_m)\in K$ and
$t_1,\ldots,t_m\in[0,2\pi)$ satisfying
$|e^{\mathrm it_i}-e^{\mathrm it_j}|\geq\delta$ for
$1\leq i<j\leq m$.
The implicit constant may depend on $\beta$, $m$, $K$, $\delta$, and $\eta$.
Here, for $q>-1$, the constant is defined by
$$
 C_\beta(q):=\lim_{N\to\infty}
 N^{-q^2/(2\beta)}\E_{\CbE_N}|P_N(1)|^q>0.
$$
\end{proposition}

With the aid of this proposition, we can prove the following lemma, which will be used in the proof of Lemma~\ref{lem:collision-coefficient-limit}.
\begin{lemma}
\label{lem:fh-moment-asymptotic}
Fix $\beta>0$ and an integer $k>0$. 
Let $t_1,\ldots,t_k\in[0, 2\pi)$ be distinct.
With the characteristic polynomial $P_N$ defined in \eqref{eq: characteristic polynomial}, we have
\begin{multline}
 \lim_{N\to\infty}N^{-2k\beta}
 \prod_{1\leq i<j\leq k}
 |e^{\mathrm it_i}-e^{\mathrm it_j}|^{4\beta}
 \E_{\CbE_N}\prod_{j=1}^k|P_N(e^{\mathrm it_j})|^{2\beta}
 =\left[
 \left(\frac\beta2\right)^{2\beta}
 \frac{\Gamma(1+\beta/2)}
 {\Gamma(1+\beta)\Gamma(1+3\beta/2)}
 \right]^k.
 \label{eq:fh-moment-asymptotic}
\end{multline}
\end{lemma}

\begin{proof}
Write $b=\beta/2$ and set
$$
 m_{N,\beta}:=\E_{\CbE_N}|P_N(1)|^{2\beta}.
$$
Setting $q=2\beta$ in \cite[Eq.~(2.6) in Proposition~2.1]{ChhaibiMeliotNajnudelNikeghbali2026}, we get
\begin{equation}
 m_{N,\beta}
 =C_\beta(2\beta)N^{2\beta}
  \bigl(1+O_\beta(N^{-1})\bigr).
 \label{eq:fh-one-point-normalization}
\end{equation}
We now determine this constant $C_\beta(2\beta)$. Using \cite[Eq.~(2.2) with $q=2\beta=4b$, $x_r=1+rb$]{ChhaibiMeliotNajnudelNikeghbali2026}, it follows
\begin{align}
 m_{N,\beta}
 &=\prod_{r=0}^{N-1}
 \frac{\Gamma(1+rb)\Gamma(1+(r+4)b)}
      {\Gamma(1+(r+2)b)^2}\notag\\
 &=\frac{\Gamma(1+b)}{\Gamma(1+2b)\Gamma(1+3b)}
 \frac{\Gamma(1+(N+2)b)\Gamma(1+(N+3)b)}
      {\Gamma(1+Nb)\Gamma(1+(N+1)b)}.
 \label{eq:fh-one-point-moment}
\end{align}
Applying Stirling's formula \cite[Eq.~(5.11.1)]{DLMF} to the Gamma ratios yields, as $N\to\infty$,
\begin{equation}
 m_{N,\beta}
 =\frac{\Gamma(1+b)}{\Gamma(1+2b)\Gamma(1+3b)}
   (Nb)^{2\beta}\bigl(1+O_\beta(N^{-1})\bigr).
 \label{eq:fh-one-point-asymptotic}
\end{equation}
Comparing \eqref{eq:fh-one-point-normalization} to \eqref{eq:fh-one-point-asymptotic}, we get
\begin{equation}
 C_\beta(2\beta)
 =\lim_{N\to\infty}N^{-2\beta}m_{N,\beta}
 =b^{2\beta}
 \frac{\Gamma(1+b)}{\Gamma(1+2b)\Gamma(1+3b)}.
 \label{eq:fh-one-point-constant}
\end{equation}

Applying Proposition~\ref{prop:fh-moment-formula} with $m=k$ and $q_1=\cdots=q_k=2\beta$, we get from \eqref{eq:fh-general-moment-asymptotic} that
\begin{align}
 \E_{\CbE_N}\prod_{j=1}^k|P_N(e^{\mathrm it_j})|^{2\beta}
 =N^{2k\beta}C_\beta(2\beta)^k
 \prod_{1\leq i<j\leq k}
 |e^{\mathrm it_i}-e^{\mathrm it_j}|^{-4\beta}
 \bigl(1+o(1)\bigr).
 \label{eq:fh-specialized-moment-formula}
\end{align}
Together with \eqref{eq:fh-one-point-constant}, we deduce \eqref{eq:fh-moment-asymptotic}.

This completes the proof.
\end{proof}

\subsection{Estimates of correlation functions}\label{sec:uniform-repulsion}
By using the integral representation \eqref{eq:correlation-density-integral}, we now derive a uniform bound for the correlation function.
\begin{lemma}
\label{lem:uniform-repulsion}
For fixed $\beta>0$ and an integer $m$, the following estimate holds uniformly in $n$ and $\mathbf{t}$:
\begin{equation}
 \rho_{n,\beta}^{(m)}(\mathbf t)
 \leq C_{\beta,m}n^m
 \prod_{1\leq i<j\leq m}\min\{1,n|e^{\mathrm it_i}-e^{\mathrm it_j}|\}^{\beta},
 \label{eq:uniform-repulsion-derived}
\end{equation}
where $C_{\beta,m}$ depends only on $\beta$ and $m$.
\end{lemma}
\begin{proof}
Let $\beta>0$ and the positive integer $m$ be fixed. 

For $n<m$,  there are no ordered $m$-tuples among $n$ distinct particles; thus $\rho_{n,\beta}^{(m)}=0$ and the claim is obvious.

For $n=m$,  we can reduce \eqref{eq:correlation-density-integral} to
$$
 \rho_{m,\beta}^{(m)}(\mathbf t)
 =\frac{m!}{\mathcal Z_{m,\beta}}
   \prod_{1\leq i<j\leq m}|e^{\ii t_i}-e^{\ii t_j}|^\beta.
$$
By the relation
\begin{equation}
      e^{\ii t_i}-e^{\ii t_j}=2\ii e^{\ii \frac{t_i+t_j}{2}}\sin\frac{t_i-t_j}{2},
\end{equation}
we have $0 \leq |e^{\ii t_i}-e^{\ii t_j}|\leq 2$, which further implies that
$$
 |e^{\ii t_i}-e^{\ii t_j}|\leq 2 \min\{1, m|e^{\ii t_i}-e^{\ii t_j}|\}.
$$
Consequently,
$$
 \rho_{m,\beta}^{(m)}(\mathbf t)
 \leq\frac{m!\,2^{\beta m(m-1)/2}}{\mathcal Z_{m,\beta}}
   \prod_{1\leq i<j\leq m}\min\{1,m|e^{\ii t_i}-e^{\ii t_j}|\}^\beta.
$$

Now we prove \eqref{eq:uniform-repulsion-derived} for $n>m$.
Setting $N=n-m\geq 1$ in \eqref{eq:correlation-density-integral} and \eqref{eq: characteristic polynomial}, we can rewrite $\rho_{n,\beta}^{(m)}(\mathbf t)$ as \eqref{eq:corrlation function in terms of moments of CP}.
Applying Proposition~\ref{prop:external-moment-bound} with $q_1=\cdots=q_m=\beta$ shows that
\begin{equation}\label{eq: rho-function-bound-1}
 \E_{\CbE_N}\prod_{i=1}^m|P_N(e^{\ii t_i})|^\beta
 \leq C_{\beta,m}N^{m\beta/2}
 \prod_{1\leq i<j\leq m}
 \min\{N,|e^{\ii t_i}-e^{\ii t_j}|^{-1}\}^{\beta}.
\end{equation}
Also, by using \eqref{eq:Selberg Integral} and $N=n-m$, we have
\begin{equation}\label{eq: asy of the ratio of partition functions}
 \frac{\mathcal Z_{N,\beta}}{\mathcal Z_{n,\beta}}
 =(2\pi)^{-m}\Gamma(1+\beta/2)^m
 \frac{\Gamma(1+(n-m)\beta/2)}{\Gamma(1+n\beta/2)}.
\end{equation}
A straightforward calculation by using Stirling's formula \cite[Eq.~(5.11.1)]{DLMF} gives, for $m$ fixed,
$$
 \frac{\Gamma(1+(n-m)\beta/2)}{\Gamma(1+n\beta/2)}
 =\left(\frac{n\beta}{2}\right)^{-m\beta/2}
 \bigl(1+O_{\beta,m}(n^{-1})\bigr),\qquad n\to\infty.
$$
Together with $n!/(n-m)!\leq n^m$ and $N\leq n$, we obtain
\begin{equation}\label{eq: rho-function-bound-2}
 \frac{n!}{(n-m)!}
 \frac{\mathcal Z_{N,\beta}}{\mathcal Z_{n,\beta}}N^{m\beta/2}
  \leq C_{\beta,m}n^m n^{-m\beta/2}N^{m\beta/2}
 \leq C_{\beta,m}n^m.
\end{equation}
Combining \eqref{eq: rho-function-bound-1} and \eqref{eq: rho-function-bound-2} with \eqref{eq:corrlation function in terms of moments of CP}, noting also $N\leq n$, we deduce \eqref{eq:uniform-repulsion-derived} for $n>m$.

This completes the proof.
\end{proof}

Let $J_1,\ldots,J_c$ be $c\geq1$ disjoint sets.
For $r=1,\ldots,c$, let each set $J_r$ contain $v_r:=|J_r|\geq2$ particles, with angles defined by $t_{r,1},\ldots,t_{r,v_r}$.
Thus we have $v:=\sum_{r=1}^c v_r$ particles in total.
Collect these angles in the following vector
\begin{equation}\label{def: t_{r,j}}
 \mathbf t=\bigl(
 \underbrace{t_{1,1},\ldots,t_{1,v_1}}_{J_1},\ldots,
 \underbrace{t_{r,1},\ldots,t_{r,v_r}}_{J_r},\ldots,
 \underbrace{t_{c,1},\ldots,t_{c,v_c}}_{J_c}
 \bigr).
\end{equation}
For an angular threshold $0<\theta_L\leq\pi$, define
\begin{equation}\label{def: Omega_{theta_L}}
 \Omega_{\theta_L}=\left\{\mathbf t\in[0,2\pi)^v:
 \min_{q\in\{-1,0,1\}}|t_{r,j}-t_{r,1}+2\pi q|\leq \theta_L
 \text{ for }1\leq r\leq c,\ 2\leq j\leq v_r\right\}.
\end{equation}
The following lemma for a correlation integral is required.

\begin{lemma}
\label{lem:nearby-particle-integral}
For every fixed $\beta>0$ and an integer $v\geq2$, we have
\begin{equation}
 \int_{\Omega_{\theta_L}}\rho_{n,\beta}^{(v)}(\mathbf t)
       \prod_{r=1}^c\prod_{j=1}^{v_r}\dd t_{r,j}
 \leq C_{\beta,v}n^v \theta_L^{v-c}
       \prod_{r=1}^c\min\{1,n\theta_L\}^{\beta v_r(v_r-1)/2},
 \label{eq:nearby-particle-integral-bound}
\end{equation}
where the constant $C_{\beta,v}$ depends only on $\beta$ and the total number of particles $v$, but not on the choices of $J_r$, $r=1,\ldots,c$.
\end{lemma}

\begin{proof}
It is noted that 
\begin{equation}\label{estimate: rho_nbetav-pre}
\int_{\Omega_{\theta_L}}\rho_{n,\beta}^{(v)}(\mathbf t)\,\mathrm{d}\mathbf t
\le |\Omega_{\theta_L}|
\sup_{\mathbf t\in\Omega_{\theta_L}}\rho_{n,\beta}^{(v)}(\mathbf t).
\end{equation}
Thus we evaluate $|\Omega_{\theta_L}|$ and $\rho_{n,\beta}^{(v)}(\mathbf t)$, respectively.

Applying \eqref{eq:uniform-repulsion-derived} with $m=v$, we get, for $\mathbf t\in\Omega_{\theta_L}$
 \begin{align}\label{estimate: rho_nbetav-1}
 \rho_{n,\beta}^{(v)}(\mathbf t)
  \leq C_{\beta,v}n^v
       \prod_{r=1}^c\prod_{1\leq i<j \leq v_r}\min\{1, n\vert e^{\ii t_{r,i}}-e^{\ii t_{r,j}} \vert\}^\beta.
 \end{align}
For $\mathbf t\in\Omega_{\theta_L}$, using periodicity and $|e^{\mathrm ix}-e^{\mathrm iy}|\leq|x-y+2\pi q|$ for $q\in\mathbb{Z}$, we have
$$
 |e^{\mathrm it_{r,j}}-e^{\mathrm it_{r,1}}|
 \leq\min_{q\in\{-1,0,1\}}|t_{r,j}-t_{r,1}+2\pi q|
 \leq \theta_L,
 \qquad 1\leq r\leq c,\quad 1\leq j\leq v_r.
$$
Hence, for $1\leq i<j\leq v_r$,
\begin{equation}\label{eq: resctric in 2theta_L}
 |e^{\mathrm it_{r,i}}-e^{\mathrm it_{r,j}}|
 \leq |e^{\mathrm it_{r,i}}-e^{\mathrm it_{r,1}}|
      +|e^{\mathrm it_{r,j}}-e^{\mathrm it_{r,1}}|\leq2\theta_L.
\end{equation}
There are $v_r(v_r-1)/2$ unordered pairs of particles in $J_r$.
Thus \eqref{estimate: rho_nbetav-1} gives
\begin{align}
 \rho_{n,\beta}^{(v)}(\mathbf t)
 &\leq C_{\beta,v}n^v
       \prod_{r=1}^c\min\{1,2n\theta_L\}^{\beta v_r(v_r-1)/2} \notag\\
 &\leq 2^{\beta v(v-1)/2}C_{\beta,v}n^v
       \prod_{r=1}^c\min\{1,n\theta_L\}^{\beta v_r(v_r-1)/2}. \label{estimate: rho_nbetav-2}
 \end{align}
The second inequality uses $\min\{1,2x\}\leq2\min\{1,x\}$ for $x\geq0$ and $\sum_{r=1}^c v_r(v_r-1)\leq v(v-1)$.

Since $0<\theta_L\leq\pi$, fixing $t_{r,1}$ restricts each subsequent $t_{r,j}$ ($2\leq j\leq v_r$) to a set of angular measure $2\theta_L$; see \eqref{eq: resctric in 2theta_L}.
Using Fubini's theorem, we have
\begin{equation}\label{estimate: rho_nbetav-3}
 |\Omega_{\theta_L}|
 =\prod_{r=1}^c\int_0^{2\pi}(2\theta_L)^{v_r-1}\dd t_{r,1}
 =(2\pi)^c(2\theta_L)^{v-c}.
\end{equation}

Combining \eqref{estimate: rho_nbetav-pre}, \eqref{estimate: rho_nbetav-2} and \eqref{estimate: rho_nbetav-3}, we finally complete the proof.
\end{proof}

\subsection{An integral estimate for polynomials}\label{sec:auxiliary-polynomial-translation}

\begin{lemma}\label{lem:smallest-polynomial-translation}
Let $d\geq 0$ be an integer, and $Q$ be a nonzero polynomial with $\deg Q\leq d$.
With $\kappa=\min(2\beta,2)$, for real $h$ such that $d|h|\leq1$, we have
\begin{equation}
 0\leq1-
 \frac{\int_0^{2\pi}|Q(e^{\mathrm it})Q(e^{\mathrm i(t+h)})|^\beta\,\dd t}
      {\int_0^{2\pi}|Q(e^{\mathrm it})|^{2\beta}\,\dd t}
 \leq C_\beta(d|h|)^\kappa.
 \label{eq:smallest-polynomial-translation}
\end{equation}
\end{lemma}

\begin{proof}
If $d=0$, \eqref{eq:smallest-polynomial-translation} is immediate.  

Otherwise, we define $u(t):=Q(e^{\mathrm it})$ and $A:=\int_0^{2\pi}|u(t)|^{2\beta}\dd t>0$.
Noting that $u$ is $2\pi$-periodic, we have
$$
 \int_0^{2\pi}|u(t+h)|^{2\beta}\,\dd t=A,
$$
and
\begin{equation}\label{eq:smallest-polynomial-translation-reduction-pre}
 A-\int_0^{2\pi}|u(t)u(t+h)|^\beta\,\dd t
 =\frac12\int_0^{2\pi}
      \bigl(|u(t+h)|^\beta-|u(t)|^\beta\bigr)^2\,\dd t\geq0.
\end{equation}
Thus 
\begin{equation}\label{eq:smallest-polynomial-translation-reduction}
   1- \frac{\int_0^{2\pi}|Q(e^{\mathrm it})Q(e^{\mathrm i(t+h)})|^\beta\,\dd t}
      {\int_0^{2\pi}|Q(e^{\mathrm it})|^{2\beta}\,\dd t}=
\frac{1}{2A}\int_0^{2\pi}(|u(t+h)|^\beta-|u(t)|^\beta)^2\,\dd t. 
\end{equation}
It remains to bound the integral on the right-hand side.

A preliminary step is required here. Since $Q$ is a nonzero polynomial of degree at most $d$, we can write
$$
      Q(z)=\sum_{j=0}^d a_j z^j.
$$
Thus $u(t)=Q(e^{\mathrm it})$ is a trigonometric polynomial of degree at most $d$.
Using the Bernstein-type inequality \cite[Theorem~1.3]{ErdelyiBernstein}, we get
\begin{equation}
 \int_0^{2\pi}|u'(t)|^p\,\dd t
 \leq d^p\int_0^{2\pi}|u(t)|^p\,\dd t,
 \qquad p>0.
 \label{eq:smallest-polynomial-derivative-bound}
\end{equation}
Iterating this inequality gives, for every integer $r\geq1$,
\begin{equation}
 \int_0^{2\pi}|u^{(r)}(t)|^p\,\dd t
 \leq d^p\int_0^{2\pi}|u^{(r-1)}(t)|^p\,\dd t
 \leq\cdots\leq d^{rp}\int_0^{2\pi}|u(t)|^p\,\dd t,
 \label{eq:smallest-polynomial-derivative-iteration}
\end{equation}
where $u^{(r)}$ denotes the $r$-th derivative of $u$ with respect to $t$.

Now we estimate \eqref{eq:smallest-polynomial-translation-reduction} for $0<\beta \leq 1$ and $\beta>1$, respectively.

\emph{Case 1: $0<\beta\leq1$.}
Using $\bigl||z|^\beta-|w|^\beta\bigr|\leq|z-w|^\beta$ for $z,w\in\C$, we have
\begin{align}\label{eq:smallest-polynomial-translation-reduction-case1}
\int_0^{2\pi}\bigl(|u(t+h)|^\beta-|u(t)|^\beta\bigr)^2\,\dd t
\leq\int_0^{2\pi}|u(t+h)-u(t)|^{2\beta}\,\dd t.
\end{align}
Since
\[
 u(t)=\sum_{j=0}^d a_j e^{\mathrm ijt},\qquad
 u^{(r)}(t)=\sum_{j=0}^d(\mathrm ij)^r a_j e^{\mathrm ijt},
 \quad r=1,2,\ldots,
\]
we get, for $d|h|\leq1$,
$$
 \sum_{r=1}^\infty\sup_{t\in\R}
       \left|\frac{h^r}{r!}u^{(r)}(t)\right|
 \leq\left(\sum_{j=0}^d|a_j|\right)
           \sum_{r=1}^\infty\frac{(d|h|)^r}{r!}
 \leq(e-1)\sum_{j=0}^d|a_j|<\infty,
$$
where $\sum_{r=1}^{\infty} 1/r!=e-1$ is utilized.
Thus the Taylor's expansion
\begin{equation}\label{eq:smallest-polynomial-translation-taylor}
 u(t+h)-u(t)=\sum_{r=1}^\infty\frac{h^r}{r!}u^{(r)}(t)
\end{equation}
converges uniformly in $t$.
Using \eqref{eq:smallest-polynomial-translation-reduction-case1}, \eqref{eq:smallest-polynomial-translation-taylor} and the Cauchy--Schwarz inequality, followed by $(\sum_r b_r)^\beta\leq\sum_r b_r^\beta$ for $b_r\geq0$ and $0<\beta\leq1$, we obtain
\begin{align}\label{eq:smallest-polynomial-translation-reduction-case1-2}
 \int_0^{2\pi}
       \bigl(|u(t+h)|^\beta-|u(t)|^\beta\bigr)^2\,\dd t
 &\leq(e-1)^\beta\sum_{r=1}^\infty
       \frac{|h|^{2\beta r}}{(r!)^\beta}
       \int_0^{2\pi}|u^{(r)}(t)|^{2\beta}\,\dd t\notag\\
 &\overset{\eqref{eq:smallest-polynomial-derivative-iteration}}{\leq} (e-1)^\beta A\sum_{r=1}^\infty
       \frac{(d|h|)^{2\beta r}}{(r!)^\beta}
 \leq C_\beta(d|h|)^{2\beta}A,
\end{align}
where we additionally use \eqref{eq:smallest-polynomial-derivative-iteration} with $p=2\beta$, $d|h|\leq1$ as well as $\sum_{r=1}^\infty(r!)^{-\beta}<\infty$.

\emph{Case 2: $\beta>1$.}
Set $v(t)=|u(t)|^\beta$. It follows that $v\in C^1$, and 
\begin{equation*}
      |v'(t)|=\beta|u(t)|^{\beta-2}\left|\mathrm{Re}(u'(t)\overline{u(t)})\right|\leq\beta|u(t)|^{\beta-1}|u'(t)|,
\end{equation*}
where we used $|\re z|\leq|z|$. Applying H\"older's inequality and \eqref{eq:smallest-polynomial-derivative-bound} with $p=2\beta$, we get
$$
 \int_0^{2\pi}|v'(t)|^2\,\dd t
 \leq\beta^2
 \left(\int_0^{2\pi}|u(t)|^{2\beta}\,\dd t\right)^{(\beta-1)/\beta}
 \left(\int_0^{2\pi}|u'(t)|^{2\beta}\,\dd t\right)^{1/\beta}
 \leq\beta^2d^2A.
$$
Therefore we obtain
\begin{equation}\label{eq:smallest-polynomial-translation-reduction-case2}
\int_0^{2\pi}\bigl(|u(t+h)|^\beta-|u(t)|^\beta\bigr)^2\dd t=
 \int_0^{2\pi}\bigl(v(t+h)-v(t)\bigr)^2\,\dd t
 \leq h^2\int_0^{2\pi}|v'(t)|^2\,\dd t
 \leq\beta^2(d|h|)^2A.
\end{equation}
Combining \eqref{eq:smallest-polynomial-translation-reduction-case1-2}, \eqref{eq:smallest-polynomial-translation-reduction-case2} and \eqref{eq:smallest-polynomial-translation-reduction}, we have
$$
 0\leq1-
 \frac{\int_0^{2\pi}|u(t)u(t+h)|^\beta\,\dd t}{A}
 \leq C_\beta(d|h|)^\kappa,
 \qquad\kappa=\min(2\beta,2).
$$

This completes the proof.
\end{proof}

\section{Proof of Lemma~\ref{lem:adjacent-pair-comparison}}\label{sec:prove first key lemma}
To prove Lemma~\ref{lem:adjacent-pair-comparison}, we compare the number of gaps between neighboring particles with that between all particle pairs.
The following estimate follows from Lemma~\ref{lem:uniform-repulsion}.
\begin{lemma}
\label{lem:auxiliary-comparison}
Fix $\beta>0$ and $x>0$.  As $n\to+\infty$, we have
\begin{equation}
 0\leq\E\left[\widetilde\chi_n\left((0,x]\times[0,2\pi)\right)-\chi_n\left((0,x]\times[0,2\pi)\right)\right]
 \leq C_\beta x^{3\beta+2}n^{-(2\beta+1)/(\beta+1)}.
 \label{eq:auxiliary-adjacency-bound}
\end{equation}
\end{lemma}

\begin{proof}
Set $\ell=x n^{-(\beta+2)/(\beta+1)}$. It follows from  the definitions \eqref{eq:smallest-marked-process} and \eqref{eq:auxiliary-all-pair-process} that
$$
 \begin{aligned}
 \chi_n((0,x]\times[0,2\pi))
 &=\sum_{i=1}^n
 1_{\{0<\theta_{i+1}-\theta_i\leq\ell\}},\\
 \widetilde\chi_n((0,x]\times[0,2\pi))
 &=\sum_{\substack{1\leq i,k\leq n\\i\ne k}}
 1_{\{0<(\theta_k-\theta_i\bmod2\pi)\leq\ell\}}.
 \end{aligned}
$$
For each non-neighboring pair $(i,k)$ where $k\neq i+1$, we can always define a triple by the following map
$$
 (i,k)\longmapsto
 \begin{cases}
 (i,i+1,k),&1\leq i<n,\\
 (n,1,k),&i=n.
 \end{cases}
$$
Together with this, it deduces that
\begin{align*}
 0 \leq \widetilde\chi_n\left((0,x]\times[0,2\pi)\right)-\chi_n\left((0,x]\times[0,2\pi)\right)
 &=\sum_{\substack{1\leq i,k\leq n\\k\not\equiv i+1\pmod n}}
 1_{\{0<(\theta_k-\theta_i\bmod2\pi)\leq\ell\}}\\
 &\leq\sum_{\substack{1\leq i,j,k\leq n\\i,j,k\ {\rm distinct}}}
 1_{\{0<(\theta_j-\theta_i\bmod2\pi)
                  <(\theta_k-\theta_i\bmod2\pi)\leq\ell\}}.
\end{align*}
Thus, applying \eqref{eq:smallest-correlation-definition} with $m=3$, we obtain
\begin{align*}
 &\E\left[\widetilde\chi_n\left((0,x]\times[0,2\pi)\right)
          -\chi_n\left((0,x]\times[0,2\pi)\right)\right]\\
 &\quad\leq\E\sum_{\substack{1\leq i,j,k\leq n\\i,j,k\ {\rm distinct}}}
 1_{\{0<(\theta_j-\theta_i\bmod2\pi)
                  <(\theta_k-\theta_i\bmod2\pi)\leq\ell\}}\\
 &\quad =\int_{[0,2\pi)^3}
 1_{\{0<(\theta_2-\theta_1\bmod2\pi)
                  <(\theta_3-\theta_1\bmod2\pi)\leq\ell\}}
 \rho_{n,\beta}^{(3)}(\theta_1,\theta_2,\theta_3)\dd \theta_1 \dd \theta_2 \dd \theta_3\\
 &\quad =\int_0^{2\pi}\int_0^\ell\int_0^v
 \rho_{n,\beta}^{(3)}(t,t+u,t+v)\dd u \dd v \dd t\\
 &\quad =2\pi\int_0^\ell\int_0^v\rho_{n,\beta}^{(3)}(0,u,v) \dd u \dd v.
\end{align*}
Here, the last equality follows from the rotation invariance of $\rho_{n,\beta}^{(3)}(\mathbf t)$, that is, $\rho_{n,\beta}^{(3)}(t,t+u,t+v) =\rho_{n,\beta}^{(3)}(0,u,v)$.

Applying Lemma~\ref{lem:uniform-repulsion}, we get
\begin{align*}
\rho_{n,\beta}^{(3)}(0,u,v)
 &\leq C_\beta n^3
 \min\{1,n|e^{\ii u}-1|\}^{\beta}
 \min\{1,n|e^{\ii v}-1|\}^{\beta}
 \min\{1,n|e^{\ii v}-e^{\ii u}|\}^{\beta}\\
 &\leq C_\beta n^{3+3\beta}u^\beta v^\beta(v-u)^\beta,
\end{align*}
where  $\min\{1,a\}\leq a$ for $a\geq0$, and $|e^{\ii s}-e^{\ii t}|\leq|s-t|$ are utilized.
Thus 
\begin{align*}
 \E\left[\widetilde\chi_n\left((0,x]\times[0,2\pi)\right)-\chi_n\left((0,x]\times[0,2\pi)\right)\right]
 &\leq C_\beta n^{3+3\beta} \int_0^\ell\int_0^v u^\beta v^\beta(v-u)^\beta \dd u  \dd v \\
 &\overset{u=vw}{=}C_\beta n^{3+3\beta} \int_0^\ell v^{3\beta+1}\dd v\int_0^1w^\beta(1-w)^\beta\dd w\\
 &=C_\beta n^{3+3\beta}\frac{\Gamma(\beta+1)^2}{(3\beta+2)\Gamma(2\beta+2)}\ell^{3\beta+2},
\end{align*}
where the Beta function is utilized for the last equality.
Recalling $\ell=x n^{-(\beta+2)/(\beta+1)}$, it yields \eqref{eq:auxiliary-adjacency-bound}.

This completes the proof.
\end{proof}

Now we are ready to prove Lemma~\ref{lem:adjacent-pair-comparison}.
\begin{proof}
Since $x>0$ is arbitrary, we can choose $x$ such that $A\subset [0,x]$.
Due to that $\widetilde\chi_n-\chi_n$ is a nonnegative counting measure, we have
$$
 1_{\{\chi_n(A\times I)\ne\widetilde\chi_n(A\times I)\}}
 \leq\widetilde\chi_n(A\times I)-\chi_n(A\times I).
$$
Thus
\begin{align*}
 \Pp\{\chi_n(A\times I)\ne\widetilde\chi_n(A\times I)\}
 &=\E\left[1_{\{\chi_n(A\times I)\ne\widetilde\chi_n(A\times I)\}}\right]\\
 &\leq\E\bigl[\widetilde\chi_n(A\times I)-\chi_n(A\times I)\bigr]\\
 &\leq\E\bigl[\widetilde\chi_n((0,x]\times[0,2\pi))-\chi_n((0,x]\times[0,2\pi))\bigr]\\
 &\overset{\eqref{eq:auxiliary-adjacency-bound}}{\leq} C_\beta x^{3\beta+2}n^{-(2\beta+1)/(\beta+1)}\longrightarrow0, \qquad n\to+\infty.
\end{align*}

This completes the proof.
\end{proof}

\section{Proof of Lemma~\ref{lem:factorial-moment-reduction}}
To prove Lemma~\ref{lem:factorial-moment-reduction}, it is sufficient to prove  \eqref{eq:auxiliary-shared-particle-reduction} and \eqref{eq:auxiliary-collision-reduction}.

\subsection{Vanishing contribution from pairs sharing particles}
\label{sec:shared-particle-contributions}
We verify \eqref{eq:auxiliary-shared-particle-reduction} at first, which shows that the contribution from pairs sharing particles vanishes as $n\to +\infty$.

We first apply Lemma~\ref{lem:nearby-particle-integral} to the fixed pairs of particles.
Fix a positive integer $k$ and an integer $v$ with $2\leq v\leq2k$. Let us consider $k$ pairs
\begin{equation}\label{eq: k pairs}
 (a_1,b_1),\ldots,(a_k,b_k),
 \qquad 1\leq a_\alpha,b_\alpha\leq v,\quad
 a_\alpha\ne b_\alpha\quad(1\leq\alpha\leq k),
\end{equation}
such that
\begin{equation}\label{eq: label v}
 \bigcup_{\alpha=1}^k\{a_\alpha,b_\alpha\}=\{1,\ldots,v\}.
\end{equation}
This shows that both pairs and particle indices could be repeatedly counted.
Let $t_1,\ldots,t_v$ be the corresponding particle angles, and define
\begin{equation}\label{def: mathcal A_{theta_L}}
 \mathcal A_{\theta_L}
 =\left\{\mathbf t\in[0,2\pi)^v:
 0<(t_{b_\alpha}-t_{a_\alpha}\bmod2\pi)\leq\theta_L
 \text{ for }1\leq\alpha\leq k\right\}.
\end{equation}

\begin{definition}[Partitions and finest partitions]\label{def:finest-partition}
Let $S$ be a nonempty finite set with $v$ elements. 
For $c\in\{1,\ldots,v\}$, a family of subsets $J_1,\ldots,J_c$ of $S$ is a \emph{partition} of $S$ if
$$
 J_r\ne\varnothing, \ 1\leq r\leq c, \qquad \qquad
 J_r\cap J_s=\varnothing, \ 1\leq r<s\leq c,\qquad \qquad
 \bigcup_{r=1}^c J_r=S.
$$
Given another partition $\widetilde J_1,\ldots,\widetilde J_d$ of $S$,
where $d\in\{1,\ldots,v\}$, we say that $J_1,\ldots,J_c$ is
\emph{finer} than $\widetilde J_1,\ldots,\widetilde J_d$ if
\[
 \forall\,1\leq r\leq c,\qquad
 \exists\,1\leq s\leq d:\qquad
 J_r\subseteq\widetilde J_s.
\]
A partition in a given family of partitions of $S$ is called
\emph{finest} if it is finer than every partition in this family.
\end{definition}

Let $J_1,\ldots,J_c$, with $1\leq c\leq v$, be the finest partition of the $v$ labelled particles satisfying
\begin{equation}\label{def: how to define J_r}
 \forall\,1\leq\alpha\leq k,\qquad
 \exists\,1\leq r\leq c:\qquad
 \{t_{a_\alpha},t_{b_\alpha}\}\subseteq J_r.
\end{equation}
Denote $v_r:=|J_r|$ and rewrite $J_r=\{t_{r,1},\ldots,t_{r,v_r}\}$ for $1\leq r\leq c$.
Thus $v_r\geq2$ and $\sum_{r=1}^c v_r=v$.

\begin{example}\label{ex:particle-pair-groups}
Both examples below consist of $k=3$ pairs.

\underline{Distinct pairs sharing a particle.}
Consider the pairs $(1,2),(2,3),(4,5)$.
The pairs $(1,2)$ and $(2,3)$ share particle $2$, so the particles with angles $t_1,t_2,t_3$ must belong to the same set.
Hence the finest partition is
\[
 ((1,2),(2,3),(4,5))
 \longmapsto
 \begin{cases}
 J_1=\{t_1,t_2,t_3\}:=\{t_{1,1},t_{1,2},t_{1,3}\},\\
 J_2=\{t_4,t_5\}:=\{t_{2,1},t_{2,2}\}.
 \end{cases}
\]
Thus $v=5$, $c=2$, $v_1=3$, and $v_2=2$.

\smallskip
\underline{Repeated pairs.}
Consider the pairs $(1,2),(1,2),(3,4)$.
The pair $(1,2)$ occurs twice, thus
$$
 ((1,2),(1,2),(3,4))
 \longmapsto
 \begin{cases}
 J_1=\{t_1,t_2\}:=\{t_{1,1},t_{1,2}\},\\
 J_2=\{t_3,t_4\}:=\{t_{2,1},t_{2,2}\}.
 \end{cases}
$$
Here $v=4$, $c=2$, and $v_1=v_2=2$.
\end{example}

\begin{proposition}\label{prop:pair-selection-integral}
For every fixed $\beta>0$ and $0<\theta_L\leq\pi/(2k)$, we have 
\begin{align}
\int_{\mathcal A_{\theta_L}}\rho_{n,\beta}^{(v)}(\mathbf t)\prod_{j=1}^{v}\dd t_j
&\leq\int_{\Omega_{2k\theta_L}}\rho_{n,\beta}^{(v)}(\mathbf t)\prod_{r=1}^c\prod_{j=1}^{v_r}\dd t_{r,j} \notag\\
&\leq C_{\beta,v}n^v(2k\theta_L)^{v-c}
 \prod_{r=1}^c\min\{1,2kn\theta_L\}^{\beta v_r(v_r-1)/2}.
\label{eq:pair-selection-integral-bound}
\end{align}
In particular,
\begin{equation}
\int_{\mathcal A_{\theta_L}}\rho_{n,\beta}^{(v)}(\mathbf t)\prod_{j=1}^{v}\dd t_j
\leq C_{\beta,k}\prod_{r=1}^c
 n^{v_r}\theta_L^{v_r-1}(n\theta_L)^{\beta v_r(v_r-1)/2}.
\label{eq:pair-selection-repulsion-bound}
\end{equation}
Here $\Omega_{\theta_L}$ and $\mathcal A_{\theta_L}$ are defined in \eqref{def: Omega_{theta_L}} and \eqref{def: mathcal A_{theta_L}}, respectively.
\end{proposition}

\begin{proof}
We now fix $\mathbf t:=(t_1,\ldots,t_v)\in\mathcal A_{\theta_L}$ and consider the finest partition $J_1,\ldots,J_c$ defined above.
Any two particles in $J_{r}$, $1\leq r\leq c$, can be connected by at most $v_r-1$ selected pairs, regardless of the order within each pair.
Also noting that each selected pair has circular distance at most $\theta_L$ by the definition of $\mathcal A_{\theta_L}$, we get
\[
 \min_{q\in\{-1,0,1\}}
 |t_{r,j}-t_{r,1}+2\pi q|
 \leq(v_r-1)\theta_L\leq2k\theta_L,
 \qquad 1\leq r\leq c,\quad 2\leq j\leq v_r.
\]
Hence $\mathcal A_{\theta_L}\subset\Omega_{2k\theta_L}$.

Applying Lemma~\ref{lem:nearby-particle-integral} with $2k\theta_L$, it yields \eqref{eq:pair-selection-integral-bound}.
Using $v\leq2k$ and $\min\{1,2kn\theta_L\}\leq2kn\theta_L$, we absorb the fixed powers of $2k$ into the constant and obtain \eqref{eq:pair-selection-repulsion-bound}.

This completes the proof.
\end{proof}

Now we are ready to prove \eqref{eq:auxiliary-shared-particle-reduction}.

\begin{proof}[Proof of \eqref{eq:auxiliary-shared-particle-reduction}]
Fix $\beta>0$ and a positive integer $k$.
Choose $M>0$ with $A\subset[0,M]$, and set $B=A\times I$ and $E_M=[0,M]\times[0,2\pi)$.

We first establish the following quantitative bound for all sufficiently large $n$:
\begin{equation}
 0\leq\E\!\left[
       \frac{\widetilde\chi_n(E_M)!}{(\widetilde\chi_n(E_M)-k)!}
       -\Xi_{n,k}(E_M^k)\right]
 \leq C_{\beta,k,M}n^{-(2\beta+1)/(\beta+1)}.
\label{eq:auxiliary-endpoint-bound}
\end{equation}
Let $\ell:=M n^{-(\beta+2)/(\beta+1)}$ and take $n$ sufficiently large such that $2k\ell\leq\pi$.  
For each particle configuration, we denote  $\mathbf i:=(i_1,j_1,\ldots,i_k,j_k)$ and define, for $1\leq\alpha\leq k$ and $1\leq\alpha<\gamma\leq k$, 
\begin{align}
X_{1,M}:=\bigl\{\mathbf i\in\{1,\ldots,n\}^{2k}: \
i_\alpha\ne j_\alpha, \quad
(i_\alpha,j_\alpha)\ne(i_\gamma,j_\gamma), \quad
0<(\theta_{j_\alpha}-\theta_{i_\alpha}\bmod2\pi)\leq\ell\bigr\}.
\label{eq:shared-particle-first-index-set}
\end{align}
Furthermore, we define two subsets of $X_{1,M}$ by
\begin{align}
&X_{2,M}:=\bigl\{\mathbf i\in X_{1,M}: \ \#\{i_1,j_1,\ldots,i_k,j_k\}=2k\bigr\}, \label{eq:distinct-index-sets}\\
&Y_{\alpha,\gamma,M}:=\bigl\{\mathbf i\in X_{1,M}: \
       \{i_\alpha,j_\alpha\}\cap\{i_\gamma,j_\gamma\}
       \ne\varnothing\bigr\},
       \qquad 1\leq\alpha<\gamma\leq k, \label{eq:shared-particle-index-sets}
\end{align}
which denote the subset with all points distinct, and the subset with two specified pairs sharing one particle, respectively.
Thus we have
$$
X_{2,M}\subset X_{1,M},\qquad
X_{1,M}\setminus X_{2,M}
=\bigcup_{1\leq\alpha<\gamma\leq k}Y_{\alpha,\gamma,M},
$$
and
\begin{equation}
\frac{\widetilde\chi_n(E_M)!}{(\widetilde\chi_n(E_M)-k)!}
=|X_{1,M}|,
\qquad
\Xi_{n,k}(E_M^k)=|X_{2,M}|.
\label{eq:shared-particle-set-counts}
\end{equation}
Consequently,
\begin{equation}
0 \leq
\frac{\widetilde\chi_n(E_M)!}{(\widetilde\chi_n(E_M)-k)!}
-\Xi_{n,k}(E_M^k)\\
=|X_{1,M}\setminus X_{2,M}|
\leq\sum_{1\leq\alpha<\gamma\leq k}|Y_{\alpha,\gamma,M}|.
\label{eq:shared-particle-set-difference}
\end{equation}
This proves the lower bound of \eqref{eq:auxiliary-endpoint-bound} after taking expectations.
In particular, for $k=1$, $X_{1,M}=X_{2,M}$ and $\Xi_{n,1}=\widetilde\chi_n$, so both \eqref{eq:auxiliary-endpoint-bound} and \eqref{eq:auxiliary-shared-particle-reduction} hold true.

Now let $k\geq2$. Noting that
\begin{equation}
\E|X_{1,M}\setminus X_{2,M}|
\leq \E \sum_{1\leq\alpha<\gamma\leq k}|Y_{\alpha,\gamma,M}|
=\frac{k(k-1)}2\E|Y_{1,2,M}|,
\label{eq:shared-particle-counting-reduction}
\end{equation}
it remains to bound the expectation of $|Y_{1,2,M}|$. 
For any tuple in $Y_{1,2,M}$, we claim that
\begin{equation*}
\#\{i_1,j_1,i_2,j_2\}=3.
\end{equation*}
Indeed, if the two pairs involve only two distinct particles, their distinctness implies that $(i_2,j_2)=(j_1,i_1)$.
This yields
\[
2\pi
=(\theta_{j_1}-\theta_{i_1}\bmod2\pi)
 +(\theta_{j_2}-\theta_{i_2}\bmod2\pi)
\leq2\ell<2\pi,
\]
a contradiction. 

Now let $\mathcal R_k$ be the finite collection of all relabelled lists $(\mathbf a,\mathbf b)$ of $k$ pairwise distinct pairs, where $\mathbf a=(a_1,\ldots,a_k)$, $\mathbf b=(b_1,\ldots,b_k)$, $a_\alpha\ne b_\alpha$ for $1\leq\alpha\leq k$, and $\#\{a_1,b_1,a_2,b_2\}=3$.
The relabelling follows the order of first appearance\footnote{For example, $((5,8),(2,5))$ becomes $((1,2),(3,1))$: the indices $5,8,2$ are assigned the labels $1,2,3$ in this order, and the second occurrence of $5$ keeps the label $1$.}, as in \eqref{eq: k pairs}--\eqref{eq: label v}. 
It could be seen that this collection depends only on $k$.
For each $(\mathbf a,\mathbf b)\in\mathcal R_k$, let $Y_{1,2,M}(\mathbf a,\mathbf b)$ consist of the tuples in $Y_{1,2,M}$ whose relabelled pairs are $(a_1,b_1),\ldots,(a_k,b_k)$.
Thus
\begin{align}\label{eq: decomposition of Y_{1,2,M}}
 Y_{1,2,M}
 =\bigsqcup_{(\mathbf a,\mathbf b)\in\mathcal R_k}
       Y_{1,2,M}(\mathbf a,\mathbf b),\qquad 
 \E|Y_{1,2,M}|
 =\sum_{(\mathbf a,\mathbf b)\in\mathcal R_k}
       \E|Y_{1,2,M}(\mathbf a,\mathbf b)|.
\end{align}
Fix $(\mathbf a,\mathbf b)\in\mathcal R_k$, and let $v=\#\{a_1,b_1,\ldots,a_k,b_k\}$.
Let $t_1,\ldots,t_v$ be the corresponding particle angles, and let $J_1,\ldots,J_c$ be the finest partition defined by \eqref{def: how to define J_r}.
Denote by $\mathcal A_\ell$ the domain in \eqref{def: mathcal A_{theta_L}} with $\theta_L=\ell$.
Moreover,
$$
v_r=|J_r|\geq2,\qquad
\sum_{r=1}^c v_r=v<2k,\qquad
\max_{1\leq r\leq c}v_r\geq3.
$$
Now applying \eqref{eq:pair-selection-repulsion-bound} with $\theta_L=\ell=M n^{-(\beta+2)/(\beta+1)}$, we have
\begin{align}
      \E|Y_{1,2,M}(\mathbf a,\mathbf b)|&=\E\sum_{\substack{1\leq p_1,\ldots,p_v\leq n\\ p_1,\ldots,p_v\ {\rm distinct}}}1_{\mathcal A_\ell}(\theta_{p_1},\ldots,\theta_{p_v}) \notag\\
      &=\int_{\mathcal A_\ell}\rho_{n,\beta}^{(v)}(\mathbf t)\prod_{j=1}^v\dd t_j \notag\\
      &\overset{\eqref{eq:pair-selection-repulsion-bound}}\leq C_{\beta,k}\prod_{r=1}^c n^{v_r}\ell^{v_r-1}(n\ell)^{\beta v_r(v_r-1)/2}\notag\\
      &=C_{\beta,k}\prod_{r=1}^cM^{v_r-1+\beta v_r(v_r-1)/2}n^{-\frac{(v_r-2)(2+\beta(v_r+1))}{2(\beta+1)}}.
\label{eq:shared-particle-class-bound}
\end{align}
Since $\max_{1\leq r\leq c}v_r\geq3$, we therefore have
$$
 \E|Y_{1,2,M}(\mathbf a,\mathbf b)|
 \leq C_{\beta,k,M}n^{-(2\beta+1)/(\beta+1)},
 \qquad (\mathbf a,\mathbf b)\in\mathcal R_k,
$$
where we used that when $v_r\geq3$, 
$$
\frac{(v_r-2)(2+\beta(v_r+1))}{2(\beta+1)}
\geq\frac{2+4\beta}{2(\beta+1)}
=\frac{2\beta+1}{\beta+1}.
$$
Summing over $\mathcal R_k$ in the decomposition of $\E|Y_{1,2,M}|$ in \eqref{eq: decomposition of Y_{1,2,M}}, and then absorbing its cardinality (depending only on $k$) into the constant, we get
$$
\E|Y_{1,2,M}|
\leq C_{\beta,k,M}n^{-(2\beta+1)/(\beta+1)}.
$$
Together with \eqref{eq:shared-particle-counting-reduction} and \eqref{eq:shared-particle-set-difference}, this proves \eqref{eq:auxiliary-endpoint-bound}, as desired.

Finally, for $r=1,2$, define
$$
X_{r,B}:=\bigl\{\mathbf i\in X_{r,M}:
Z_n(i_\alpha,j_\alpha)\in B
\text{ for }1\leq\alpha\leq k\bigr\}.
$$
Since $B\subset E_M$, it follows that
$$
X_{1,B}\setminus X_{2,B}
=\bigl\{\mathbf i\in X_{1,M}\setminus X_{2,M}:
 Z_n(i_\alpha,j_\alpha)\in B
 \text{ for }1\leq\alpha\leq k\bigr\}\subseteq X_{1,M}\setminus X_{2,M}.
$$
Consequently,
$$
0\leq\frac{\widetilde\chi_n(B)!}{(\widetilde\chi_n(B)-k)!}-\Xi_{n,k}(B^k)
=|X_{1,B}\setminus X_{2,B}|\leq|X_{1,M}\setminus X_{2,M}|.
$$
Taking expectations and using \eqref{eq:auxiliary-endpoint-bound} gives
$$
0\leq\E\!\left[\frac{\widetilde\chi_n(B)!}
       {(\widetilde\chi_n(B)-k)!}\right]-\E\Xi_{n,k}(B^k)
\leq C_{\beta,k,M}n^{-(2\beta+1)/(\beta+1)}
 \longrightarrow0, \qquad n\to+\infty.
$$

This completes the proof of \eqref{eq:auxiliary-shared-particle-reduction}.
\end{proof}

\subsection{Approximation of $\E \Xi_{n,k}$}\label{sec:pair-comparison}
We now turn to \eqref{eq:auxiliary-collision-reduction}.

Denote the angles in the $j$-th pair by $(t_j,s_j)$ and set
\begin{equation}\label{eq:pair-gap-h_j}
 h_j:=(s_j-t_j\bmod2\pi),
 \qquad j=1,\ldots,k.
\end{equation}
Introduce $\mathbf h:=(h_1,\ldots,h_k)\in[0,2\pi)^k$, and  $\boldsymbol\psi:=(\psi_1,\ldots,\psi_k)$, where each $\psi_j$ is a nonnegative $2\pi$-periodic measurable function on $[0,2\pi)$.
We now define
\begin{align}
 \mathcal T_{n,k}^{\boldsymbol\psi}(\mathbf h)
 :={}& n^{-k(\beta+2)}\int_{[0,2\pi)^k}
 \frac{\rho_{n,\beta}^{(2k)}
 (t_1,t_1+h_1,\ldots,t_k,t_k+h_k)}
 {\prod_{j=1}^k|2\sin(h_j/2)|^\beta}
 \prod_{j=1}^k\psi_j(t_j)\,\dd t_j,\label{eq:smallest-integrated-pair-density-a}\\
 \mathcal T_{n,k}(\mathbf h)
 :={}&\mathcal T_{n,k}^{(1,\ldots,1)}(\mathbf h). \label{eq:smallest-integrated-pair-density-b}
\end{align}
Using \eqref{eq:uniform-repulsion-derived}, it follows
\begin{equation}
 0\leq
 \frac{\rho_{n,\beta}^{(2k)}(t_1,t_1+h_1,\ldots,t_k,t_k+h_k)}
 {\prod_{j=1}^k|2\sin(h_j/2)|^\beta}
 \leq C_{\beta,k}n^{2k}
 \prod_{j=1}^k
 \frac{\min\{1,n|2\sin(h_j/2)|\}^\beta}{|2\sin(h_j/2)|^\beta}
 \leq C_{\beta,k}n^{k(\beta+2)}.
 \label{eq:cancelled-density-bound}
\end{equation}
This quotient extends continuously to $h_j=0$ for each $j=1,\ldots,k$ by the interpretation of the correlation density as a limit.

With $\mathcal T_{n,k}^{\boldsymbol\psi}(\mathbf h)$ as defined in \eqref{eq:smallest-integrated-pair-density-a}, we have the following lemma.
\begin{lemma}\label{lem:smallest-weighted-fusion}
Fix $\beta>0$, an integer $k>0$ and $n>2k$. 
Let $h_j$ be such that $0\leq h_j\leq1/n$ for $1\leq j\leq k$.
For bounded nonnegative $2\pi$-periodic measurable functions $\boldsymbol\psi=(\psi_1,\ldots,\psi_k)$, we have
\begin{equation}
 \left|\mathcal T_{n,k}^{\boldsymbol\psi}(\mathbf h)
       -\mathcal T_{n,k}^{\boldsymbol\psi}(\mathbf0)\right|
 \leq C_\beta\left(\prod_{r=1}^k\|\psi_r\|_\infty\right)
       \sum_{j=1}^k(n|h_j|)^{\kappa/2}
       \mathcal T_{n,k}(\mathbf0),
 \label{eq:smallest-borel-fusion}
\end{equation}
where $\kappa=\min(2\beta,2)$.
\end{lemma}

\begin{proof}
Set
$$
 \mathbf h^{(0)}=\mathbf h,\qquad
 \mathbf h^{(j)}=(\underbrace{0,\ldots,0}_{j\text{ entries}},
                         h_{j+1},\ldots,h_k),
 \quad 1\leq j\leq k.
$$
Thus $\mathbf h^{(k)}=\mathbf0$.

Now fix $1\leq j\leq k$.  For fixed $u_1,\ldots,u_{n-2k}$ and $t_\ell$, $1\leq\ell\leq k$, $\ell\ne j$, we define the polynomial
$$
 Q_j(z):=
 \prod_{r=1}^{n-2k}(z-e^{\mathrm iu_r})
 \prod_{\ell=1}^{j-1}(z-e^{\mathrm it_\ell})^2
 \prod_{\ell=j+1}^{k}
 \bigl[(z-e^{\mathrm it_\ell})(z-e^{\mathrm i(t_\ell+h_\ell)})\bigr].
$$
It is readily seen that the polynomial $Q_j$ is monic, and
$$
 \deg Q_j=(n-2k)+2(j-1)+2(k-j)=n-2,\qquad
 (n-2)|h_j|\leq\frac{n-2}{n}<1.
$$
Hence $Q_j$ satisfies the conditions of Lemma~\ref{lem:smallest-polynomial-translation} with $d=n-2$.

Write $v_j(t)=|Q_j(e^{\mathrm it})|^\beta$.  By \eqref{eq:smallest-integrated-pair-density-a}, \eqref{eq:correlation-density-integral} and Fubini's theorem, we get
\begin{align}
 \mathcal T_{n,k}^{\boldsymbol\psi}(\mathbf h^{(j-1)})
 &=\int_{[0,2\pi)^{n-2k}\times[0,2\pi)^{k-1}}
     \left(\prod_{\substack{1\leq\ell\leq k\\\ell\ne j}}
                       \psi_\ell(t_\ell)\right)
     \left[\int_0^{2\pi}\psi_j(t)v_j(t)v_j(t+h_j)\,\dd t\right]
     \dd\mu_j,\label{eq:fusion-conditional-integrals-a}\\
 \mathcal T_{n,k}^{\boldsymbol\psi}(\mathbf h^{(j)})
 &=\int_{[0,2\pi)^{n-2k}\times[0,2\pi)^{k-1}}
     \left(\prod_{\substack{1\leq\ell\leq k\\\ell\ne j}}
                       \psi_\ell(t_\ell)\right)
     \left[\int_0^{2\pi}\psi_j(t)v_j(t)^2\,\dd t\right]
     \dd\mu_j, \label{eq:fusion-conditional-integrals-b}
\end{align}
where 
\begin{multline*}
 \dd\mu_j:={}\frac{n!}{(n-2k)!\,\mathcal Z_{n,\beta}\,n^{k(\beta+2)}}
 \prod_{1\leq r<s\leq n-2k}
       |e^{\mathrm iu_r}-e^{\mathrm iu_s}|^\beta
       \prod_{\substack{1\leq\ell\leq k\\\ell\ne j}}
       \prod_{r=1}^{n-2k}\prod_{\varepsilon=0}^{1}
       |e^{\mathrm i(t_\ell+\varepsilon h_\ell^{(j)})}
                         -e^{\mathrm iu_r}|^\beta\\
 \times\prod_{\substack{1\leq\ell<m\leq k\\\ell,m\ne j}}
       \prod_{\varepsilon=0}^{1}\prod_{\delta=0}^{1}
       |e^{\mathrm i(t_\ell+\varepsilon h_\ell^{(j)})}
        -e^{\mathrm i(t_m+\delta h_m^{(j)})}|^\beta
 \prod_{r=1}^{n-2k}\dd u_r
       \prod_{\substack{1\leq\ell\leq k\\\ell\ne j}}\dd t_\ell,
\end{multline*}
with $h_\ell^{(j)}$ being the $\ell$-th coordinate of $\mathbf h^{(j)}$.

Using Lemma~\ref{lem:smallest-polynomial-translation}, \eqref{eq:smallest-polynomial-translation-reduction-pre}--\eqref{eq:smallest-polynomial-translation-reduction}, and noting also the periodicity of $v_j$,  we get
\begin{multline}
0\leq\int_0^{2\pi}v_j(t)^2\,\dd t-\int_0^{2\pi}v_j(t)v_j(t+h_j)\,\dd t\\
=\frac12 \int_0^{2\pi}[v_j(t+h_j)-v_j(t)]^2\,\dd t
 \leq C_\beta(n|h_j|)^\kappa
                   \int_0^{2\pi}v_j(t)^2\,\dd t.
 \label{eq:fusion-one-variable-square}
\end{multline}
Taking $\boldsymbol\psi\equiv(1,\ldots,1)$ in \eqref{eq:fusion-conditional-integrals-a}--\eqref{eq:fusion-conditional-integrals-b} and applying \eqref{eq:fusion-one-variable-square}, it follows from \eqref{eq:smallest-integrated-pair-density-b} that
\begin{equation}\label{eq:fusion-one-variable-square-integral}
 0\leq\mathcal T_{n,k}(\mathbf h^{(j)})
       -\mathcal T_{n,k}(\mathbf h^{(j-1)})
 \leq C_\beta(n|h_j|)^\kappa
                   \mathcal T_{n,k}(\mathbf h^{(j)}).
\end{equation}
Consequently, for $1\leq j\leq k$,
\begin{equation}\label{eq:fusion-one-variable-square-integral-bound}
\mathcal T_{n,k}(\mathbf h^{(j)})\leq \mathcal T_{n,k}(\mathbf h^{(k)}) = \mathcal T_{n,k}(\mathbf0).
\end{equation}

For bounded measurable functions $\boldsymbol\psi$, by the Cauchy--Schwarz inequality and \eqref{eq:fusion-one-variable-square}, we have
\begin{align}  
 \left|\int_0^{2\pi}\psi_j(t)v_j(t)
                  [v_j(t+h_j)-v_j(t)]\,\dd t\right|
 &\leq\|\psi_j\|_\infty
       \left(\int_0^{2\pi}v_j(t)^2\,\dd t\right)^{1/2}
       \left(\int_0^{2\pi}[v_j(t+h_j)-v_j(t)]^2\,\dd t\right)^{1/2} \notag\\
 &\leq C_\beta\|\psi_j\|_\infty(n|h_j|)^{\kappa/2}
                  \int_0^{2\pi}v_j(t)^2\,\dd t.\label{eq:fusion-one-variable-square-integral-weighted}
\end{align}
Using \eqref{eq:fusion-conditional-integrals-a}--\eqref{eq:fusion-conditional-integrals-b}, we get from \eqref{eq:fusion-one-variable-square-integral-weighted} 
that
\begin{align}
 \left|\mathcal T_{n,k}^{\boldsymbol\psi}(\mathbf h^{(j-1)})
       -\mathcal T_{n,k}^{\boldsymbol\psi}(\mathbf h^{(j)})\right|
 \leq
 \left(\prod_{\substack{1\leq\ell\leq k\\\ell\ne j}}
                         \|\psi_\ell\|_\infty\right)
 \mathcal T_{n,k}(\mathbf h^{(j)})
 C_\beta\|\psi_j\|_\infty(n|h_j|)^{\kappa/2}.
\end{align}
With this, we get, for bounded measurable functions, 
\begin{align*}
 \left|\mathcal T_{n,k}^{\boldsymbol\psi}(\mathbf h)
       -\mathcal T_{n,k}^{\boldsymbol\psi}(\mathbf0)\right|
 &\leq\sum_{j=1}^k
   \left|\mathcal T_{n,k}^{\boldsymbol\psi}(\mathbf h^{(j-1)})
       -\mathcal T_{n,k}^{\boldsymbol\psi}(\mathbf h^{(j)})\right|\\
 &\leq C_\beta\left(\prod_{r=1}^k\|\psi_r\|_\infty\right)
       \sum_{j=1}^k(n|h_j|)^{\kappa/2}
                   \mathcal T_{n,k}(\mathbf h^{(j)})\\
 &\overset{\eqref{eq:fusion-one-variable-square-integral-bound}}{\leq} C_\beta\left(\prod_{r=1}^k\|\psi_r\|_\infty\right)
       \left(\sum_{j=1}^k(n|h_j|)^{\kappa/2}\right)
                   \mathcal T_{n,k}(\mathbf0).
\end{align*}

This completes the proof.
\end{proof}

\begin{proof}[Proof of \eqref{eq:auxiliary-collision-reduction}]
Throughout this proof, take $n>2k$.
For a nonnegative measurable function $F$ on $E^k$, we define
\begin{align}
 \Xi_{n,k}(F)
 :=\sum_{\substack{1\leq i_1,j_1,\ldots,i_k,j_k\leq n\\
                    \text{all }2k\text{ indices distinct}}}F\bigl(Z_n(i_1,j_1),\ldots,Z_n(i_k,j_k)\bigr) 
 =\int_{E^k}F\,\dd\Xi_{n,k}. 
\end{align}
With $h_j$ defined in \eqref{eq:pair-gap-h_j} for $1\leq j\leq k$, we have from \eqref{eq:smallest-correlation-definition} that
\begin{multline}
 \E\Xi_{n,k}(F)
 =\int_{[0,2\pi)^k}\int_{(0,2\pi)^k}
 F\!\left(\bigl(n^{(\beta+2)/(\beta+1)}h_j,t_j\bigr)_{j=1}^k\right)\\
 \times\rho_{n,\beta}^{(2k)}
 (t_1,t_1+h_1,\ldots,t_k,t_k+h_k)
 \prod_{j=1}^k\dd h_j \prod_{j=1}^k\dd t_j.
 \label{eq:auxiliary-correlation-integral}
\end{multline}
Using \eqref{eq:correlation-density-integral} with $m=2k$, the $G_{n,k}$ in \eqref{eq:fh-collision-density} can be written as
\begin{equation}
G_{n,k}(\mathbf t)
 =n^{-k(\beta+2)}
 \lim_{\substack{\mathbf h\to\mathbf0\\\mathbf h\in(0,2\pi)^k}}
 \frac{\rho_{n,\beta}^{(2k)}
 (t_1,t_1+h_1,\ldots,t_k,t_k+h_k)}
 {\prod_{j=1}^k|2\sin(h_j/2)|^\beta}.
 \label{eq:collision-density-zero-separation}
\end{equation}
Moreover, by \eqref{eq:cancelled-density-bound}, we have
\begin{equation}
 0 \leq G_{n,k}(\mathbf t)\leq C_{\beta,k},
 \qquad \mathbf t\in[0,2\pi)^k,\quad n>2k.
 \label{eq:fh-collision-density-bound}
\end{equation}
For bounded nonnegative $2\pi$-periodic measurable functions
$\boldsymbol\psi=(\psi_1,\ldots,\psi_k)$, the definition
\eqref{eq:smallest-integrated-pair-density-a} therefore gives
\begin{equation}
 \mathcal T_{n,k}^{\boldsymbol\psi}(\mathbf0)
 =\int_{[0,2\pi)^k}G_{n,k}(\mathbf t)
       \prod_{j=1}^k\psi_j(t_j)\,\dd t_j.
 \label{eq:weighted-collision-coefficient}
\end{equation}
In particular,
\begin{equation}
B_{n,k}(I)=\mathcal T_{n,k}^{(1_I,\ldots,1_I)}(\mathbf0),
\quad \text{ and } \quad 
B_{n,k}=B_{n,k}([0,2\pi))=\mathcal T_{n,k}(\mathbf0),
 \label{eq:smallest-integrated-coefficient}
\end{equation}
where $1_I$ is the indicator function of $I\subset [0,2\pi)$, extended $2\pi$-periodically.
Consequently,
\[
 0\leq B_{n,k}(I)\leq B_{n,k}\leq C_{\beta,k}.
\]

Choose $M>0$ with $A\subset[0,M]$ and fix $\boldsymbol\psi=(1_I,\ldots,1_I)$.
For $\mathbf u\in[0,M]^k$, set $\mathbf h=n^{-(\beta+2)/(\beta+1)}\mathbf u$.
As $n\to+\infty$, it follows
\begin{equation}\label{upperbound: nh_j<1}
 0\leq nh_j=n^{-1/(\beta+1)}u_j \leq M n^{-1/(\beta+1)}\leq1.
\end{equation}
Now taking $F=1_{(A\times I)^k}$, it follows that
$$
 F\!\left(\bigl(n^{(\beta+2)/(\beta+1)}h_j,t_j\bigr)_{j=1}^k\right)
 =\prod_{j=1}^k1_A\!\left(n^{(\beta+2)/(\beta+1)}h_j\right)1_I(t_j).
$$
Substituting this into \eqref{eq:auxiliary-correlation-integral}, and using \eqref{eq:smallest-integrated-pair-density-a} with $\boldsymbol\psi=(1_I,\ldots,1_I)$,
we deduce that
\begin{align}\label{eq: rewerite EXi_{n,k}}
 \E\Xi_{n,k}((A\times I)^k)
 ={}&\int_{A^k}
 \mathcal T_{n,k}^{\boldsymbol\psi}(\mathbf h)
 \prod_{j=1}^k
 \left[u_j^\beta
 \left|\frac{2\sin(h_j/2)}{h_j}\right|^\beta\right]
 \prod_{j=1}^k\dd u_j.
\end{align}

\noindent
By $\mathcal T_{n,k}(\mathbf0)=B_{n,k}\leq C_{\beta,k}$, we get from \eqref{upperbound: nh_j<1} and \eqref{eq:smallest-borel-fusion} that
\begin{align}\label{eq:desired-est-a}
 \sup_{\mathbf u\in[0,M]^k}
 \left|\mathcal T_{n,k}^{\boldsymbol\psi}(\mathbf h)
       -\mathcal T_{n,k}^{\boldsymbol\psi}(\mathbf0)\right|
 \leq C_{\beta,k,M}n^{-\kappa/(2(\beta+1))}.
\end{align}
Moreover, Taylor's expansion shows $0\leq1-|2\sin(h/2)/h|^\beta\leq C_\beta h^2$ for sufficiently small $h\geq0$.
Therefore we have
\begin{multline*}
 0\leq1-\prod_{j=1}^k\left|\frac{2\sin(h_j/2)}{h_j}\right|^\beta
  \leq\sum_{j=1}^k\left(1-\left|\frac{2\sin(h_j/2)}{h_j}\right|^\beta\right)
  \leq C_\beta\sum_{j=1}^k h_j^2\\
  =C_\beta n^{-2(\beta+2)/(\beta+1)}\sum_{j=1}^k u_j^2
  \leq C_\beta kM^2n^{-2(\beta+2)/(\beta+1)},
\end{multline*}
where we used $|2\sin(h_j/2)/h_j|\leq 1$ for the second inequality. Thus
\begin{align}\label{eq:desired-est-b}
\sup_{\mathbf u\in[0,M]^k}
 \left|\prod_{j=1}^k
       \left|\frac{2\sin(h_j/2)}{h_j}\right|^\beta-1\right|
 \leq C_{\beta,k,M}n^{-2(\beta+2)/(\beta+1)}.
\end{align}
By \eqref{eq:smallest-integrated-coefficient}, we get
\begin{multline*}
\mathcal T_{n,k}^{\boldsymbol\psi}(\mathbf h)
       \prod_{j=1}^k\left|\frac{2\sin(h_j/2)}{h_j}\right|^\beta
       -B_{n,k}(I)\\
 =
\left[\mathcal T_{n,k}^{\boldsymbol\psi}(\mathbf h)
             -\mathcal T_{n,k}^{\boldsymbol\psi}(\mathbf0)\right]
       \prod_{j=1}^k\left|\frac{2\sin(h_j/2)}{h_j}\right|^\beta
+B_{n,k}(I)
       \left[\prod_{j=1}^k\left|\frac{2\sin(h_j/2)}{h_j}\right|^\beta-1\right].
\end{multline*}
With this identity and \eqref{eq: rewerite EXi_{n,k}}, we have
\begin{align}
&\left|\E\Xi_{n,k}((A\times I)^k)-\left(\int_Au^\beta\,\dd u\right)^kB_{n,k}(I)\right|\notag\\
&=\left|\int_{A^k}\left[
\mathcal T_{n,k}^{\boldsymbol\psi}(\mathbf h)\prod_{j=1}^k\left|\frac{2\sin(h_j/2)}{h_j}\right|^\beta-B_{n,k}(I)\right]\prod_{j=1}^k u_j^\beta\prod_{j=1}^k\dd u_j\right| \notag\\
&\leq 
\int_{A^k}
       \left|\mathcal T_{n,k}^{\boldsymbol\psi}(\mathbf h)
             -\mathcal T_{n,k}^{\boldsymbol\psi}(\mathbf0)\right|
       \prod_{j=1}^k\left|\frac{2\sin(h_j/2)}{h_j}\right|^\beta
       \prod_{j=1}^k u_j^\beta\prod_{j=1}^k\dd u_j\notag\\
&\hspace*{15em}+B_{n,k}(I)\int_{A^k}
       \left|\prod_{j=1}^k
       \left|\frac{2\sin(h_j/2)}{h_j}\right|^\beta-1\right|
       \prod_{j=1}^k u_j^\beta\prod_{j=1}^k\dd u_j\notag\\
&\leq C_{\beta,k,M}n^{-\kappa/(2(\beta+1))}
       \int_{A^k}\prod_{j=1}^k u_j^\beta\prod_{j=1}^k\dd u_j
       +C_{\beta,k,M}n^{-2(\beta+2)/(\beta+1)}
       \int_{A^k}\prod_{j=1}^k u_j^\beta\prod_{j=1}^k\dd u_j,
\end{align}
where we additionally used \eqref{eq:desired-est-a}, \eqref{eq:desired-est-b} and $0\leq B_{n,k}(I)\leq C_{\beta,k}$ for the last inequality.
Due to $A\subset[0,M]$,
$$
 \int_{A^k}\prod_{j=1}^k u_j^\beta\prod_{j=1}^k\dd u_j
 =\left(\int_Au^\beta\,\dd u\right)^k
 \leq\left(\int_0^M u^\beta\,\dd u\right)^k
 =\left(\frac{M^{\beta+1}}{\beta+1}\right)^k.
$$
Consequently, as $n\to+\infty$
$$
 \left|\E\Xi_{n,k}((A\times I)^k)
       -\left(\int_Au^\beta\,\dd u\right)^kB_{n,k}(I)\right|
 \leq C_{\beta,k,M}
       \left(n^{-\kappa/(2(\beta+1))}
             +n^{-2(\beta+2)/(\beta+1)}\right)\longrightarrow0.
$$
This completes the proof of \eqref{eq:auxiliary-collision-reduction}.
\end{proof}

Combining \eqref{eq:auxiliary-shared-particle-reduction} and \eqref{eq:auxiliary-collision-reduction}, we finish the proof of Lemma~\ref{lem:factorial-moment-reduction}.

\section{Proof of Lemma~\ref{lem:collision-coefficient-limit}}\label{sec:coefficients}
\begin{proof}[Proof of Lemma~\ref{lem:collision-coefficient-limit}]
Fix $\beta>0$, an integer $k>0$, and a Borel set $I\subset[0,2\pi)$.  
Put $b=\beta/2$, $N=n-2k$, and $\mathbf t=(t_1,\ldots,t_k)$ with $n>2k$.

Using $n!/N!=n^{2k}(1+O_k(n^{-1}))$, \eqref{eq:Selberg Integral} and \eqref{eq: asy of the ratio of partition functions} with $m=2k$, we obtain, as $n\to\infty$,
\begin{align}
 \frac{n!\,\mathcal Z_{N,\beta}\,N^{2k\beta}}
 {N!\,\mathcal Z_{n,\beta}\,n^{k(\beta+2)}}
 &=\frac{n!\,N^{2k\beta}}{N!\,n^{k(\beta+2)}}
 \frac{\Gamma(1+b)^{2k}}{(2\pi)^{2k}}
 \frac{\Gamma(1+Nb)}{\Gamma(1+nb)}\notag\\
 &=\left(\frac{\Gamma(1+b)^2b^{-\beta}}{(2\pi)^2}\right)^k
 \left(\frac Nn\right)^{2k\beta}
 \bigl(1+O_{\beta,k}(n^{-1})\bigr)
 \longrightarrow
 \left(\frac{\Gamma(1+b)^2b^{-\beta}}{(2\pi)^2}\right)^k.
 \label{eq:fh-normalization-limit}
\end{align}
Using this limit and applying Lemma~\ref{lem:fh-moment-asymptotic} to \eqref{eq:fh-collision-density}, for distinct $t_1,\ldots,t_k$, it shows that
\begin{align}
 G_{n,k}(\mathbf t)
 \longrightarrow
 \left[
 \frac{\Gamma(1+b)^2b^{-\beta}}{(2\pi)^2}
 \frac{b^{2\beta}\Gamma(1+b)}
 {\Gamma(1+2b)\Gamma(1+3b)}
 \right]^k
 \overset{\eqref{eq:smallest-gap-A-beta}}{=}\left(\frac{A_\beta}{2\pi}\right)^k, \quad \text{ as } n\to\infty.
 \label{eq:fh-collision-density-limit}
\end{align}
Since the upper bound of $G_{n,k}(\mathbf t)$ in \eqref{eq:fh-collision-density-bound} is integrable on $I^k$, the dominated convergence theorem implies
$$
 \lim_{n\to\infty}B_{n,k}(I)
 =\int_{I^k}\left(\frac{A_\beta}{2\pi}\right)^k
       \prod_{j=1}^k\dd t_j
 =\left(\frac{A_\beta|I|}{2\pi}\right)^k.
$$

This completes the proof of Lemma~\ref{lem:collision-coefficient-limit}.
\end{proof}

\end{document}